\documentclass[11pt]{article}
\usepackage{amssymb,amsmath,color,amsfonts,float,amscd,amsthm,bm,mathrsfs} % font used for R in Real numbers
\usepackage{authblk}
\allowdisplaybreaks[4]

\catcode`!=11
\let\!int\int \def\int{\displaystyle\!int}
\let\!lim\lim \def\lim{\displaystyle\!lim}
\let\!sum\sum \def\sum{\displaystyle\!sum}
\let\!sup\sup \def\sup{\displaystyle\!sup}
\let\!inf\inf \def\inf{\displaystyle\!inf}
\let\!cap\cap \def\cap{\displaystyle\!cap}
\let\!max\max \def\max{\displaystyle\!max}
\let\!min\min \def\min{\displaystyle\!min}

\let\oldsection\section
\renewcommand\section{\setcounter{equation}{0}\oldsection}

\def\na{\nabla}
\def\p{\partial}
\def\dv{\mbox{div}}

\def\bT{{\mathbb T}}

\def\rmd{\mathrm{d}}

\newcommand{\Real}{\mathbb R}

\newtheorem{theorem}{Theorem}[section]
\newtheorem{lemma}[theorem]{Lemma}
\newtheorem{corollary}[theorem]{Corollary}

\theoremstyle{definition}

\theoremstyle{remark}
\newtheorem{remark}[theorem]{Remark}

\begin{document}
\title{
%Global nonlinear stability of the
%sheared magnetic field for the 2D incompressible viscous non-resitive MHD}
Global nonlinear stability of the 2D incompressible viscous non-resistive MHD near a nondegenerate magnetic field
% Deletion reason: The original title contains a spelling error and is missing the indefinite article.
}
\author{
Yuan Cai
\footnote{School of Mathematical Sciences; LMNS and Shanghai Key Laboratory for Contemporary Applied Math, Fudan University, Shanghai 200433, P. R. China.  Email: caiy@fudan.edu.cn}
\and
Jingyi Song\footnote{School of Mathematical Sciences, Fudan University, Shanghai 200433, P. R. China. Email: 23110840009@m.fudan.edu.cn}
}
\date{}
\maketitle
\begin{abstract}
We consider the viscous non-resistive incompressible  magnetohydrodynamics on the two dimensional torus.
Assume that the initial data are smooth, that the $x_1$-average of the first component of the initial magnetic field is bounded away from zero and that the corresponding average of its second component vanishes.
 If the mean zero part of the initial velocity, the deviation of the first magnetic component from its $x_1$-average, and the second component of the initial magnetic field are sufficiently small in certain Sobolev spaces, we establish global in time existence of classical solutions and temporal decay of the corresponding perturbations in Sobolev norms.
%\rev{We consider the viscous, non-resistive, incompressible magnetohydrodynamic equations on the two-dimensional torus. Assume that the initial data are smooth, that the $x_1$-average of the first component of the initial magnetic field is bounded away from zero, and that the corresponding average of its second component vanishes. If the mean-zero part of the initial velocity and the magnetic perturbation from the resulting shear profile are sufficiently small in Sobolev spaces, we establish global-in-time existence of smooth solutions and temporal decay of the corresponding perturbations in %Sobolev norms.}
%% Deletion reason: The abstract is rewritten for grammatical precision and to describe the actual mean-zero velocity assumption rather than the vaguer term high-frequency part.
\end{abstract}

\par


%\tableofcontents

\section{Introduction}
The magnetohydrodynamic equations are fundamental to the study of electrically conducting fluids, such as plasmas, liquid metals, and electrolytes. The field was initiated by Hannes Alfv\'en \cite{Al,Al2}, who was awarded the Nobel Prize in Physics in 1970. The MHD equations share important features with the Navier--Stokes equations but possess a richer mathematical structure: the velocity field obeys the Navier--Stokes equations with the Lorentz force generated by the magnetic field, while the magnetic field satisfies the non-resistive induction equation arising from Maxwell--Faraday theory. We refer to \cite{Bis,Davi,PF} for detailed introductions to this system.

In the present article, we study the following
incompressible viscous non--resistive magnetohydrodynamics on the two dimensional torus $x=(x_1,x_2)\in\mathbb T^2:=\mathbb R^2/\mathbb Z^2$:
\begin{equation}\label{mhd-eq}
\begin{cases}
\p_t \tilde u+\tilde u\cdot \na \tilde u-\Delta \tilde u+\nabla \tilde p\;=\;\tilde H\cdot \nabla \tilde H\,,\\
\p_t \tilde H+\tilde u\cdot\nabla \tilde H\;=\;\tilde H\cdot\nabla {\tilde u}\,, \\
\hbox{div}\, {\tilde u}\;=\;\hbox{div}\, \tilde H\;=\;0\,, \\
({\tilde u},\tilde H)|_{t=0}\;=\;(\tilde u^0,\tilde H^0)\,,
\end{cases}
\quad (t,x)\in \Real^+\times \mathbb T^2\,,
\end{equation}
where $\tilde u=(\tilde u_1,\tilde u_2)^\top$ and $\tilde H=(\tilde H_1,\tilde H_2)^\top$ represent the velocity field and the magnetic field, respectively,
and $\tilde p=q+\frac12|\tilde H|^2$ is the scalar total pressure, where $q$ denotes the fluid pressure.

%Equations \eqref{mhd-eq} can be applied to plasmas when the plasmas strongly collide, or the resistivity are extremely small due to these collisions \cite{Caba}. For the nonlinear MHD system, a strong enough magnetic field will reduce the nonlinear interactions \cite{Kr} and inhibit formation of strong gradients. This effect was observed in direct numerical simulations for the ideal MHD system (i.e. inviscid and non-resistive) with periodic boundary conditions \cite{FPSM}. When the background magnetic filed is $(1,0)^\top$, i.e. in the case that the velocity field and magnetic field are sufficiently close to the equilibrium state $\left( (0,0)^\top,(1,0)^\top \right)$, there are many interesting results.

Equations \eqref{mhd-eq} model collisional plasmas in regimes where magnetic resistivity is negligible \cite{Caba}. For the nonlinear MHD system, a sufficiently strong magnetic field can reduce nonlinear interactions \cite{Kr} and inhibit the formation of strong gradients. This effect has been observed in direct numerical simulations of the ideal MHD system (that is, the inviscid and non-resistive system) with periodic boundary conditions \cite{FPSM}.
When the background magnetic filed is $(1,0)^\top$, i.e. in the case that the velocity field and magnetic field are sufficiently close to the equilibrium state $\left( (0,0)^\top,(1,0)^\top \right)$, there are many results.
Lin, Xu and Zhang \cite{LXZ1} established the global existence of small solutions to the 2-D MHD equations.
For more studies,
we refer to \cite{RWXZ, ZhangT, DPZ} for the two dimensional case, and to \cite{AZ, CHZ, LZ14, LZ, PZZ, XZ, DZ, TW} for the three dimensional case.
Recently,  Han, Zhao and the first author of this paper \cite{CHZ26} obtained the global nonlinear asymptotic stability of the two dimensional
viscous and non-resistive MHD
%in the two dimensional periodic strip $\mathbb{T}\times\mathbb{R}$
under Lagrangian coordinates.
In this paper, we consider the incompressible viscous and non-resistive MHD system with a nondegenerate shear magnetic profile
%. Actually, we are consider the problem that with a shear background which is taken to be the
which is the $x_1$-average of the first component of the initial magnetic field.

We first introduce a Galilean transformation to remove the zero Fourier mode of the velocity field.
By integration by parts and the periodic boundary condition, we have
\begin{align*}
&\frac{\mathrm{d}}{\mathrm{d}t}\int_{\mathbb{T}^2}{\tilde u}(t,x)\;\mathrm{d}x\;=\;\textbf{0}\,.
\end{align*}
Thus the zero Fourier mode of the velocity field is constant:
\begin{align*}
    U\;&:=\;\int_{\mathbb{T}^2}{\tilde u^0}(x)\;\mathrm{d}x\;=\;\int_{\mathbb{T}^2}{\tilde u}(t,x)\;\mathrm{d}x\,.
 %   c_B\;&:=\;\int_{\mathbb{T}^2}{\tilde B_1^0}(x)\;\mathrm{d}x\;=\;\int_{\mathbb{T}^2}{\tilde B_1}(t,x)\;\mathrm{d}x\,.
\end{align*}
Then we introduce the Galilean transformation:
\begin{equation*}
    \begin{cases}
        u(t,x)\;:=\;\tilde u(t,x+Ut) - U\,, \\
        H(t,x)\;:=\;\tilde H(t,x+Ut)\,, \\
        p(t,x)\;:=\;\tilde p(t,x+Ut)\,.
    \end{cases}
\end{equation*}
By the chain rule, we obtain $\p_t u=(\p_t+U\cdot\na)\tilde u$. Thus the new unknowns $(u,H,p)$ satisfy the same system as $(\tilde u,\tilde H,\tilde p)$ in \eqref{mhd-eq}, but with a mean-zero initial velocity:
\begin{equation}\label{mhd-G}
\begin{cases}
\p_t u+u\cdot \na u-\Delta u+\nabla p\;=\;H\cdot \nabla H\,,\\
\p_t H+u\cdot\nabla H\;=\;H\cdot\nabla {u}\,, \\
\hbox{div}\, {u}\;=\;\hbox{div}\, H\;=\;0\,, \\
(u,H)|_{t=0}\;=\;(u^0, H^0)=\;(\tilde u^0-\int_{\mathbb{T}^2}{\tilde u^0}(x)\;\mathrm{d}x, \tilde H^0)\,.
\end{cases}
\end{equation}
Now we have the zero mean property for the velocity field:
\begin{align}
    \int_{\mathbb{T}^2}{u}(t,x)\;\mathrm{d}x\;=\;\int_{\mathbb{T}^2}u^0(x)\;\mathrm{d}x\;=\;\textbf{0}\,. \label{i-2}
\end{align}

Set
\begin{align*}
B(x_2)\;&:=\;\int_{\mathbb{T}}{ \tilde{H}^0_1}(x_1,x_2)\;\mathrm{d}x_1\,.
\end{align*}
The profile function $B(x_2)$ is a smooth periodic function on $\mathbb{T}$.
 We assume that $B(x_2)$ has the sign preserving property.
Without loss of generality, we assume
%to possess strictly positive upper and lower bounds:
\begin{equation}\label{xi-pi}
B(x_2) \geq m>0
\end{equation}
for some positive constant $m$, and
\begin{align}\label{xi-deri}
\|B'\|_{C^{s+1}(\mathbb T)}\le L\,.%,\notag
\end{align}
%Set $M_B:=\|B\|_{C^0(\mathbb T)}$.
We prove the global existence of strong solutions for the system \eqref{mhd-G} near the equilibrium $({\bf{0}}, ( B  ,0)^\top)$.

Let $H=(B(x_2),0)^\top+{b}$ with ${b}=(b_1,b_2)^\top$. Then the system \eqref{mhd-G} becomes
% Deletion reason: The perturbation is introduced for the Galilean-transformed system, not for the original equation, and the sentence structure is corrected.
\begin{equation}\label{MHD-shear-Euler}
\begin{cases}
\p_t {u}-\Delta {u}-B\p_1{b}-b_2( B  ',0)^\top  +\na p\;=\;-{u}\cdot\nabla {u}+{b}\cdot\na {b}\, ,\\
%[(B(y),0)+b]\cdot\nabla [(B(y),0)+b],\qquad (t,x,y)\in\R^+\times\R^2, \\
\p_t {b}-B\p_1 {u} + u_2( B  ',0)^\top\;=\; - {u}\cdot \na {b}+{b}\cdot\nabla {u}\,, \\
\dv\, {u} \;=\;\dv\, {b}\;=\; 0\,, \\
({b},{u})|_{t=0}\;=\;({b}^0,{u}^0)\,,
\end{cases}
\end{equation}
with periodic boundary conditions.

%Denote the low frequency of $f$ by
%\begin{align*}
%\bar{f}=\int_{\mathbb T^2}f(x)\,\mathrm dx.
%\end{align*}
%We often  use the decomposition
%\begin{align*}
%u(t,x)=\bar u(t)+\bigl(u(t,x)-\bar u(t)\bigr),\qquad
%b(t,x)=\bar b(t)+\bigl(b(t,x)-\bar b(t)\bigr).
%\end{align*}

Throughout the paper, we make the following zero mean assumption on the initial data:
\begin{align}
%\int_{\mathbb{T}^2}b_1^0\;\mathrm{d}x\;=0 ,\quad
\int_{\mathbb{T}}b_2^0(z,x_2)\;\mathrm{d}z\;=\;0,\, \forall\,\, x_2\in \bT\,.\label{i-3}
\end{align}
The main result of this paper is stated in the following theorem. %(\textcolor{red}{The position of this theorem need to be changed.})
\begin{theorem}\label{thm}
Let $s\ge5$. Assume $B(x_2)$ satisfies \eqref{xi-pi} and \eqref{xi-deri}.
Suppose $ u^0 \in H^s(\mathbb{T}^2)$, $b^0 \in H^s(\mathbb{T}^2)$ with $\mathrm{div}\, u^0=\mathrm{div}\, b^0=0$,
$\int_{\mathbb{T}} u^0\;\mathrm{d}x = \textbf{0}$, and the assumption
\eqref{i-3} is satisfied.
Then there exists a small constant $\epsilon_0>0$, depending only on $s,m,L$, such that for any  $0<\epsilon\le\epsilon_0$, if the initial data satisfy
% Deletion reason: The smallness threshold is not absolute: the potential estimate and the nonlinear closure depend on the background profile, including its amplitude.
\begin{align}
\|{u}^0\|_{H^{s}}^2+\|b^0\|_{H^{s}}^2\;\le\;\epsilon\,,\label{ii}
\end{align}
the system \eqref{MHD-shear-Euler} admits a unique global $H^s$ solution $({u},b, p)$ satisfying, for all $t\in[0,\infty)$,
\begin{align*}
\|{u}(t)\|_{H^{s}}^2+\| b(t)\|_{H^{s}}^2
+\int_0^t\|\na{u}(\tau)\|_{H^s}^2\;\mathrm{d}\tau\;\le\;C\epsilon\,,
\end{align*}
for some $C>0$ depending only on $s,m,L$.
Let $\psi$ be the zero-mean potential of $b$:
%Moreover, let ${h}=(h_1,h_2)^\top$ be defined by $h_1=b_1+B'B^{-1}\psi$ and $h_2=b_2$, where $\psi$ is defined by \eqref{phi-equ} and \eqref{phi-int-zero}.
\[
\Delta \psi=\na^\perp\cdot  b\,,\qquad
\int_{\mathbb T^2} \psi(t,x)\,\mathrm dx=0\,,\qquad
 b=\na^\perp \psi \,.
\]
Then for $k\in \mathbb{Z}$, the following estimates hold:
\begin{align}
&\;\int_0^t(s+\tau)^{s-1-k}\|\p_1{b}(\tau)\|_{H^{k}}^2\;\mathrm{d}\tau\;\le\;C\epsilon\,,
\,\,0\le k\le s-1\,,\nonumber\\
&\;(s+t)^{s-k}\big(\|\p_1{u}(t)\|_{H^{k}}^2+\|\p_1{b}(t)\|_{H^{k}}^2\big) \nonumber \\
&+\int_0^t(s+\tau)^{s-k}\|\na \p_1{u}(\tau)\|_{H^k}^2\;\mathrm{d}\tau\;\le\;C\epsilon\,,
\,\,1\le k\le s-1\,,
\label{asymp1}\\
%&\; \int_0^t(s+\tau)^{s-1}\| \p_1{h}(\tau)\|_{L^2}^2\;\mathrm{d}\tau\;\le\;C\epsilon\,,\nonumber\\
&\; (s+t)^{s-k}\|{u}(t)\|_{H^k}^2
+\int_0^t(s+\tau)^{s-k}\|\na {u}(\tau)\|_{H^k}^2\;\mathrm{d}\tau\;\le\;C\epsilon\,,
\,\,1\le k\le s\,, \label{asymp2}\\
&\; \|{\psi}(t)\|_{L^2}^2\;\le\;C\epsilon\,. \nonumber
\end{align}
\end{theorem}
\begin{remark}
For divergence free magnetic field, the condition \eqref{i-3} is equivalent to
\begin{align} \label{i-4}
\int_{\mathbb{T}^2} b_2^0\,\mathrm{d}x \;=\;0 \,.
\end{align}
It is trivial that \eqref{i-3} implies \eqref{i-4}.
On the other hand, taking the integral of  $\dv\, {b}= 0$ in $x_1$ over $\bT$ yields
\begin{align*}
\int_{\mathbb{T}}b_2^0(z,x_2)\;\mathrm{d}z\;=\; \text{constant}.
\end{align*}
Together with \eqref{i-4} implies \eqref{i-3}.
\end{remark}

\begin{remark}
Under the zero-integral assumptions \eqref{i-3},
the non-time decaying low frequency component of
$b_2$ vanishes.
%An interesting question is whether \eqref{i-3} can be removed.
This assumption seems to be a structural condition.
 Under the method in this paper, it cannot be removed even for the case $ B  =1$.
% Deletion reason: Cannot is written as one word.
\end{remark}
\begin{remark}
When $B$ is negative and \eqref{xi-pi} is replaced by
\begin{align*}
0<m\le-B\,,
\end{align*}
the same method also applies.
\end{remark}

\begin{remark}
Assume that the initial data are smooth, that the $x_2$-average of the second component of the initial magnetic field is bounded away from zero and that the $x_2$-average of its first component vanishes.
If the mean zero part of the initial velocity, the deviation of the second magnetic component from its $x_2$-average, and the first component of the initial magnetic field are sufficiently small in certain Sobolev spaces, we can similarly establish global in time existence of classical solutions and temporal decay of the corresponding perturbations in Sobolev norms.
\end{remark}

%\begin{remark}
%%The sharp temporal decay for the linearized equation under constant background magnetic field $e_1$. Compare.
%The temporal decay rate for $\|\p_1 h(t)\|_{H^k}$  is sharp in the sense that it recovers the same algebraic decay exponent as the linearized estimate of constant-coefficient.
%The temporal decay rate for $\|\p_1 u(t)\|_{H^k}$  and $\|u(t)\|_{H^k}$ may not be sharp,
%since their linear counterparts decay faster.
%\end{remark}

\begin{remark}
The decay rate for $\|\partial_1h(t)\|_{H^k}$ agrees with the optimal
uniform rate for the constant-coefficient linearized system in the
same Sobolev class. To see this, take $\xi=1$ on
$\mathbb T^2=(\mathbb R/\mathbb Z)^2$. The linearized equations are
\[
  \partial_tu-\Delta u=\partial_1h,\qquad
  \partial_th=\partial_1u,
  \qquad\text{so that}\qquad
  \partial_t^2h-\Delta\partial_th-\partial_1^2h=0.
\]
Write $\widehat f(t,\lambda)
=\int_{\mathbb T^2}f(t,x)e^{-2\pi i\lambda\cdot x}\,dx$
for the Fourier coefficient at $\lambda=(\lambda_1,\lambda_2)\in\mathbb Z^2$.
For $\lambda_1\ne0$, the characteristic roots are
\[
  r_\pm(\lambda)
  =-\frac{(2\pi)^2|\lambda|^2}{2}
   \pm\frac12\sqrt{(2\pi)^4|\lambda|^4-4(2\pi)^2\lambda_1^2}.
\]
Here and below, $\sim$ denotes comparability up to positive constants.
Since $\lambda_2\in\mathbb Z$ is unbounded, the slow decay rate
$-r_+(\lambda)\sim\lambda_1^2/|\lambda|^2$ can be arbitrarily small.
The worst regime is $|\lambda_1|=1$, $|\lambda_2|=N\gg1$.
Then $-r_+(\lambda)\sim N^{-2}$, so the slow mode decays like
$e^{-ct/N^2}$ and retains order-one amplitude at $t=N^2$.
Let $s\ge1$ and $0\le k\le s$.
Assume $\|u(0)\|_{H^s}+\|h(0)\|_{H^s}\le\epsilon_0$ and
$\int_{\mathbb T^2}u(0,x)\,dx=0$. Diagonalization gives the slow
factor $e^{r_+(\lambda)t}$ for $h$ and
the additional factor $r_+(\lambda)/(2\pi i\lambda_1)$ for $u$ by $\partial_th=\partial_1u$.
The fast modes and the horizontal average of $u$ decay exponentially.
Thus, by Parseval's identity, for $0\le k\le s-1$,
\[
  \|\partial_1h(t)\|_{H^k}
     \lesssim\epsilon_0(1+t)^{-(s-k)/2},\qquad
  \|u(t)\|_{H^k}+\|\partial_1u(t)\|_{H^k}
     \lesssim\epsilon_0(1+t)^{-(s-k+2)/2}.
\]
The estimate for $u$ alone also holds at $k=s$; the initial $H^s$
bound does not control $\partial_1h(0)$ or $\partial_1u(0)$ in $H^s$.

To see sharpness, choose real, divergence-free data on the slow mode
at $\lambda=\pm(1,N)$ with
$|\widehat h(0,(1,N))|\sim\epsilon_0N^{-s}$. At $t=N^2$, the
$H^k$ weight is of order $N^k$, the multiplier $2\pi i\lambda_1$
of $\partial_1$ has constant modulus, and
$|r_+(\lambda)/(2\pi i\lambda_1)|\sim N^{-2}$. Hence
\[
  \|\partial_1h(N^2)\|_{H^k}\sim\epsilon_0N^{k-s},\qquad
  \|u(N^2)\|_{H^k}\sim\|\partial_1u(N^2)\|_{H^k}
     \sim\epsilon_0N^{k-s-2}.
\]
Thus the exponent $(s-k)/2$ for $\|\partial_1h(t)\|_{H^k}$ cannot
be improved uniformly on bounded $H^s$ data. The same exponent for
$\|u(t)\|_{H^k}$ and $\|\partial_1u(t)\|_{H^k}$ may not be sharp,
since their linear counterparts decay one power of time faster.
\end{remark}

%\begin{remark}
%The asymptotics of \eqref{MHD-shear-Euler} follows directly from the bounds \eqref{asymp1} and \eqref{asymp2}.
%\end{remark}

%\begin{remark}
%It is interesting to study the corresponding problem on other domains.
%
%$\bullet$ Whole space $\bT\times \bR$: need some more estimate of the low frequency of $u_1$.
%
%$\bullet$ Whole space $\mathbb{R}^2$
%
%The transformation \eqref{b} remains can be generalized on $\mathbb{R}^2$. However, the present analysis relies on the Poincar\'e inequality, which is ineffective in the whole two dimensional space.
%
%$\bullet$ Three dimensional torus $\bT^3$
%
%
%The transformation \eqref{b} can be adjusted for the three dimensional problem.
%However, the proof in this paper relies on the two dimensional structure of the system
%and does not extend to the three dimensional case.
%Even for $ B  =1$, global solutions on $\mathbb{T}^3$ were obtained in \cite{PZZ} under the odd-even assumptions on the initial data.
%\end{remark}

We now state the corresponding result for the original system \eqref{mhd-eq}.
%\begin{corollary}\label{thm-original}
%Let $s\ge5$ and $u^0,H^0\in H^s(\mathbb T^2)$. Define
%\[
%U:=\int_{\mathbb T^2}u^0(x)\,\mathrm dx,\qquad
%B(x_2):=\int_{\mathbb T}H_1^0(x_1,x_2)\,\mathrm dx_1,\qquad
%b^0:=H^0-(B,0)^\top .
%\]
%Assume $B\ge m>0$, $\|B'\|_{C^{s+1}}\le L$, $\operatorname{div}u^0=\operatorname{div}H^0=0$, and $\int_{\mathbb T}H_2^0(x_1,x_2)\,\mathrm dx_1=0$ for every $x_2\in\mathbb T$. There exists $\epsilon_0>0$, depending only on $s,m,L,M_B$, such that if
%\[
%\|u^0-U\|_{H^s}^2+\|b^0\|_{H^s}^2\le\epsilon\le\epsilon_0,
%\]
%then \eqref{mhd-eq} admits a unique global $H^s$ strong solution. Moreover, the solution obtained from Theorem~\ref{thm} satisfies
%\[
%\tilde u(t,x)=u(t,x-Ut)+U,\qquad
%\tilde H(t,x)=(B(x_2),0)^\top+b(t,x-Ut),\qquad
%\tilde p(t,x)=p(t,x-Ut),
%\]
%and all bounds and decay estimates in Theorem~\ref{thm} hold for $u(t,x-Ut)=\tilde u(t,x)-U$ and for the magnetic perturbation $b(t,x-Ut)$, with unchanged spatial norms.
%\end{corollary}
%}

\begin{corollary}\label{thm-original}
Let $s\ge5$, and let $\tilde u^0,\tilde H^0\in H^s(\mathbb T^2)$ be the initial data
of the original system \eqref{mhd-eq}, with
$\operatorname{div} \tilde u^0=\operatorname{div} \tilde H^0=0$.
Define
%\begin{align*}
%U=(U_1,U_2)^\top
%&:=\int_{\mathbb T^2}\tilde u^0(x)\,\mathrm dx,\\
%B_0(x_2)
%&:=\int_{\mathbb T} \tilde H_1^0(x_1,x_2)\,\mathrm dx_1,\\
%b^0(x)
%&:=H^0(x)-(B_0(x_2),0)^\top .
%\end{align*}
%\begin{align*}
$U=(U_1,U_2)^\top
:=\int_{\mathbb T^2}\tilde u^0(x)\,\mathrm dx$,
$B(x_2)
:=\int_{\mathbb T} \tilde H_1^0(x_1,x_2)\,\mathrm dx_1$,
$b^0(x):=H^0(x)-(B_0(x_2),0)^\top$.
Assume that
\[
B(x_2)\ge m>0\,,\qquad
\|B'\|_{C^{s+1}(\mathbb T)}\le L\,,
\]
and that
\[
\int_{\mathbb T}H_2^0(x_1,x_2)\,\mathrm dx_1=0\,,
\qquad\text{for every }x_2\in\mathbb T \,.
\]
%Set $M_B:=\|B\|_{C^0(\mathbb T)}$.
There exists a small constant
$\epsilon_0>0$, depending only on $s,m,L$, such that if
\[
\|u^0-U\|_{H^s(\mathbb T^2)}^2
+\|H^0-(B,0)^\top\|_{H^s(\mathbb T^2)}^2
\le\epsilon\le\epsilon_0\,,
\]
then the original system \eqref{mhd-eq} admits a unique global in time
strong solution $(\tilde u,\tilde H,\tilde p)$.
%%with $\tilde p$ determined up to an arbitrary function of time.
%Moreover,
%\[
%\int_{\mathbb T^2}\tilde u(t,x)\,\mathrm dx=U
%\qquad\text{for all }t\ge0.
%\]
%For $t\ge0$, define
%%the transported shear magnetic profile and the
%%corresponding magnetic perturbation by
Define
\begin{align*}
\tilde B(t,x_2)&:=B(x_2-U_2t)\,,\\
\tilde b(t,x)
&:=\tilde H(t,x)-(\tilde B(t,x_2),0)^\top
=\tilde H(t,x)-(B(x_2-U_2t),0)^\top .
\end{align*}
Let $\tilde\psi$ be the zero-mean potential of $\tilde b$:
\[
\Delta\tilde\psi=\na^\perp\cdot\tilde b\,,\qquad
\int_{\mathbb T^2}\tilde\psi(t,x)\,\mathrm dx=0\,,\qquad
\tilde b=\na^\perp\tilde\psi\, .
\]
%Define
%\[
%\tilde h(t,x):=
%\left(
%\tilde b_1(t,x)
%+\frac{B_0'(x_2-U_2t)}{B_0(x_2-U_2t)}
%\tilde\psi(t,x),\,
%\tilde b_2(t,x)
%\right)^\top .
%\]
There exists a constant $C>0$, depending only on $s,m,L$ and
independent of $t,\epsilon,U$, such that for all $t\ge0$,
\begin{align}
&\|\tilde u(t)-U\|_{H^s}^2
+\left\|\tilde H(t)-(\tilde B(t),0)^\top\right\|_{H^s}^2
+\int_0^t\|\na\tilde u(\tau)\|_{H^s}^2\,\mathrm d\tau
\le C\epsilon \,.
\label{original-energy}
\end{align}
Furthermore, the following temporally weighted estimates hold:
\begin{align}
&\int_0^t(s+\tau)^{s-1-k}
\|\p_1\tilde H(\tau)\|_{H^k}^2\,\mathrm d\tau
\le C\epsilon\,,
\qquad 0\le k\le s-1\,,
\label{original-asymp1}\\
&(s+t)^{s-k}
\left(
\|\p_1\tilde u(t)\|_{H^k}^2
+\|\p_1\tilde H(t)\|_{H^k}^2
\right)\notag\\
&\qquad
+\int_0^t(s+\tau)^{s-k}
\|\na\p_1\tilde u(\tau)\|_{H^k}^2\,\mathrm d\tau
\le C\epsilon\,,
\qquad 1\le k\le s-1\,,
\label{original-asymp2}\\
&(s+t)^{s-k}\|\tilde u(t)-U\|_{H^k}^2
+\int_0^t(s+\tau)^{s-k}
\|\na\tilde u(\tau)\|_{H^k}^2\,\mathrm d\tau
\le C\epsilon\,,
\qquad 1\le k\le s\,,
\label{original-asymp3}\\
&\|\tilde\psi(t)\|_{L^2}^2\le C\epsilon \,.
\label{original-potential}
\end{align}
%Here $\p_1\tilde u=\p_1(\tilde u-U)$ and
%$\na\tilde u=\na(\tilde u-U)$, since $U$ is a constant vector.
%If $u^0,H^0\in C^\infty(\mathbb T^2)$, then
%$\tilde u,\tilde H,\tilde p$ are $C^\infty$ in space and time for $t>0$.
\end{corollary}

We now highlight the key ideas of the paper.
%It suffices to study system \eqref{MHD-shear-Euler} near the equilibrium $({\bf{0}}, {\bf{0}})$.
If $ B  =1$, the system \eqref{MHD-shear-Euler} reduces to
\begin{equation*}%\label{MHD-e1}
\begin{cases}
\p_t {u}-\Delta {u}-\p_1{b} +\na p\;=\;-{u}\cdot\nabla {u}+{b}\cdot\na {b}\, ,\\
%[(B(y),0)+b]\cdot\nabla [(B(y),0)+b],\qquad (t,x,y)\in\R^+\times\R^2, \\
\p_t {b}-\p_1 {u}=\; - {u}\cdot \na {b}+{b}\cdot\nabla {u}\, . %, \\
%\dv\, {u} \;=\;\dv\, {b}\;=\; 0\,, \\
%({b},{u})|_{t=0}\;=\;({b}^0,{u}^0)\,,
\end{cases}
\end{equation*}
This is a well-studied partially dissipative wave system.
For non-uniform $ B(x_2)$, the system \eqref{MHD-shear-Euler} contains two distinct types of extra linear terms. The first consists of the linear terms $b_2( B  ',0)^\top$ and $u_2( B  ',0)^\top$ appearing in \eqref{MHD-shear-Euler}. % are the main obstructions to a direct energy estimate.
Indeed, testing the equations \eqref{MHD-shear-Euler} by $(u,b)$  yields
\begin{align*}
\frac12\frac{\mathrm{d}}{\mathrm{d}t} \big(\|u\|_{L^2}^2+\|b\|_{L^2}^2\big)+\|\nabla u\|_{L^2}^2=\int_{\mathbb{T}^2}  B  '(b_2u_1-u_2b_1)\mathrm{d} x\,.
\end{align*}
The terms on the right-hand side of the above expression have no definite sign. A direct application of H\"older's and Gronwall's inequalities yields only an exponential in time bound on the basic energy, and higher-order derivatives are therefore difficult to control by this direct approach.
The second type stems from the nonlocal linear pressure term. Applying the divergence operator $\na\cdot$ to the first equation of  \eqref{MHD-shear-Euler} yields
\begin{align*}
\Delta p \;=\; \Delta p_L+\Delta p_N \;=\; 2 B  ' \p_1 b_2- {\rm{div}}\big( {u}\cdot\nabla {u} - {b}\cdot\na {b} \big)\,,
\end{align*}
where we have decomposed the pressure into its linear and nonlinear parts: $p=p_L+p_N$.
The linear contribution
\begin{align*}
p_L=2\Delta^{-1}( B  ' \p_1 b_2)\,
\end{align*}
is problematic because $ B  '(x_2)$ is not small.
Both types of linear terms appear to be ``bad'' contributions to the system.
They are the main obstacles to studying  long time existence of solutions.
% Deletion reason: The plural noun and standard closing quotation marks and hyphenation are required.
When dealing with such a complicated linear system involving nonlocal operators,
 one might resort to delicate spectral analysis to study its linear (in)stability.
 %Surprisingly,
 We show that an elementary energy method suffices to prove the global nonlinear asymptotic stability.

\textbf{Reformulation of the problem}

We now reformulate the problem
so as to ``absorb" the two linear terms $b_2( B  ',0)^\top$ and $u_2( B  ',0)^\top$.
Since ${b}$ is divergence free and $\int_{\mathbb{T}^2} b\,\mathrm{d}x=\textbf{0}$, as proved at the beginning of Section~2.1, we introduce the potential function $\psi$ satisfying $\nabla^\perp\psi=b$. The equation governing $\psi$ is derived in Section 2.1 and reads:
\begin{equation}
\p_t\psi+{u}\cdot\na\psi\;=\; B   u_2\,.\label{psi}
\end{equation}
Now we introduce the new unknowns ${h}=(h_1,h_2)$ by:
\begin{align}\label{b}
h_1:\;=\;b_1+\frac{ B  '}{ B  } \psi\,,\quad h_2: \;=\;b_2\,.
\end{align}
Then the original system \eqref{MHD-shear-Euler} in $({u},{b})$ is recast into the following system for $({u},{h})$:
\begin{equation}\label{ns}
\begin{cases}
\p_t{u}-\Delta{u}- B  \p_1{h}+\na p\;=\;-{u}\cdot\na{u}+{b}\cdot\na{b}\,, \\
\p_t{h}- B  \p_1{u}\;=\;-{u}\cdot\na{b}+{b}\cdot\na{u}+{r}\,,
\end{cases}
\end{equation}
where
\begin{equation*}
{r}\;=\;\Big( B  ' B  ^{-1}(-{u}\cdot\na\psi),\;0\Big)^\top\,.
\end{equation*}
Thus the two linear terms $b_2( B  ',0)^\top$ and $u_2( B  ',0)^\top$ are absorbed into the new formulation $\eqref{ns}$.

We shall treat the energy estimate for
$(u,h)$ rather than $(u,b)$.
Under the assumptions \eqref{xi-pi}, \eqref{xi-deri} and \eqref{i-3},
the Sobolev norms of the magnetic field $b$  are bounded by those of $h$ up to the tail $\|\psi(t)\|_{L^2}$, and likewise for $\p_1{b}$  by $\p_1{h}$.

Note that the new formulation \eqref{ns} still contains a troublesome linear pressure term.
We thus incorporate this term into the linear part and write the new formulation \eqref{ns} as follows:
%Hence \eqref{ns} becomes
\begin{equation}\label{s}
\begin{cases}
\p_t{u}-\Delta{u}- B  \p_1{h}+\na p_L\;=\;{f}_u-\na p_N\,, \\
\p_t{h}- B  \p_1{u}\;=\;{f}_h\,,
\end{cases}
\end{equation}
where
\begin{align*}
{f}_u\;=&\;-{u}\cdot\na{u}+{b}\cdot\na{b}\,, \\
{f}_h\;=&\;-{u}\cdot\na{h}+{b}\cdot\na{u}+{f}_r\,,\\
{f}_r\;=&\;\big(\p_2( B  ' B  ^{-1})u_2\psi,\;0\big)^\top\,.
\end{align*}
Here, to preserve the symmetry of the system, we rewrite the nonlinearity for $\eqref{ns}$
by using the commutation
\begin{align*}
 B  ' B  ^{-1}(-{u}\cdot\na\psi)\;=\;-{u}\cdot\na( B  ' B  ^{-1}\psi)+{u}\cdot\na( B  ' B  ^{-1})\psi\,.
\end{align*}

It is crucial to establish a consistent energy estimate for the linear system \eqref{s}.
In the $L^2$-level energy estimate, testing the equation \eqref{s} with the multiplier $(u,h)$
yields the estimate for
$\|u\|^2_{L^2} + \|h\|^2_{L^2}+\|\nabla u\|^2_{L^2_{t,x}}. $
To obtain the weak dissipation for $\|\p_1 h\|^2_{L^2_{t,x}},$
one might try the standard multiplier $\p_1 h$.
However, the new unknown $h$ is not divergence free, leaving the linear pressure term $\nabla p_L$
uncontrolled. Instead, we use the multiplier $ B  ^{-1}\p_1 h$, thanks to the identity
\begin{equation*}
\textrm{div} ( B  ^{-1}h)=0\,,
\end{equation*}
the linear pressure term vanishes, and the desired dissipation follows.

To establish global in time existence of solutions, we introduce
anisotropic, temporally weighted energy norms that exploit the system's inherent structure, allowing us to close the energy estimate for the nonlinear system.

%\del{In the higher-order $\dot{H}^b$-level ($1\leq b\leq a$) energy estimate,
%the linear commutators are generated when $\p_2-$derivative is applied the nontrivial background state $ B  $.
%They are absorbed by its dissipative energy and the lower order counterpart via an iterative scheme. Similar estimates also hold when temporal weights are incorporated.}
In the higher-order $\dot H^k$ energy estimates ($1\le k\le s$), linear commutators are generated when a $\p_2$-derivative is applied to the nontrivial background state $B(x_2)$. They are absorbed by the dissipative energy and its lower-order counterpart through an iterative scheme. Similar estimates hold when temporal weights are incorporated.

Throughout the paper,
repeated spatial indices are summed from $1$ to $2$.
For a scalar- or vector-valued function $f$, we denote its usual $L^p$ norm by $\|f\|_{L^p}$.
%For a nonnegative integer $s$,
%we define $(f\mid g)_{L^2} :=\int_{\T\times\R}f\cdot g\,\rmd z$, $(f\mid g)_{H^s} :=\sum_{|\alpha|\le s} (\pa^\alpha f\mid\pa^\alpha g)_{L^2}.$
%For a Banach space $X$ and $1\le p\le\infty$, we write
%$L_t^p(X):=L^p(0,T;X)$, where $(0,T)$ is the time
%interval under consideration.
For nonnegative quantities $X$ and $Y$, we write
$X\lesssim Y$ if $X\le CY$ for some constant $C>0$,
and $X\gtrsim Y$ if $Y\lesssim X$.
%We write $X\simeq Y$ if both $X\lesssim Y$ and
%$Y\lesssim X$ hold.
Constants denoted by $C$ and constants implicit in $\lesssim$ may depend on $s,m,L$, but are independent of $t$ and $\epsilon$.

The remainder of this paper is organized as follows. In Section~2, we derive the evolution equation for the potential of the magnetic field, introduce temporally weighted energy norms, state the main a priori estimate, and prove Theorem~\ref{thm}. Section~3 collects several elementary estimate.  In Section~4, we establish higher-order and temporally weighted linear energy estimates. In Section~5, we estimate the nonlinear terms and close the energy estimate.

\section{Magnetic potential,  weighted energy norms and energy ansatz}

\subsection{Potential function of magnetic field}
By using $\int_{\mathbb T^2}b^0\,\mathrm dx=0$, we imply that   $\int_{\mathbb T^2}b(t,x)\,\mathrm dx=0$ for all $t$.
The potential of the magnetic field is defined through the following equation
\begin{align*} %\label{phi-equ}
\Delta \psi=\nabla^\perp\cdot b,\,\,\textrm{in}\,\,\mathbb{T}^2\,.
\end{align*}
Since $\int_{\mathbb T^2}\nabla^\perp\cdot b\,\mathrm dx=0$,
a Fourier series expansion shows that this elliptic equation on $\mathbb T^2$ is solvable and that the solution is unique up to an additive constant. We normalize this constant by setting
\begin{align*} %\label{phi-int-zero}
\int_{\mathbb{T}^2} \psi\,\mathrm{d}x=0\,.
\end{align*}
Because $\int_{\bT^2}b\,\rmd x=0$ and $\operatorname{div}b=0$, the normalized potential satisfies
\[
b=\na^\bot\psi=(-\p_2\psi,\p_1\psi)^\top.
\]
The Poincar\'e inequality yields
\begin{align*}
2\pi \| \psi\|_{L^2} \leq \|\nabla \psi \|_{L^2}=\| b \|_{L^2} \,.
\end{align*}
Next, we calculate
\begin{align*}
\Delta \p_t\psi=\nabla^\perp\cdot \p_t b
=\Delta(u_2b_1-b_2u_1)+\Delta( B   u_2)\,.
\end{align*}
This yields
\begin{align*}
\Delta \big(\p_t\psi-u_2b_1+b_2u_1-  B   u_2 \big)=0\,.
\end{align*}
Similarly, this elliptic equation on $\mathbb{T}^{2}$
determines its solution up to a function depending only on time:
\begin{equation}
\p_t\psi+{u}\cdot\na\psi- B   u_2\;=\; c(t)\,.\label{psi-c}
\end{equation}
Since $\int_{\mathbb{T}^2}u\,\mathrm dx=\mathbf 0$ and $\operatorname{div}u=0$, there exists a periodic stream function $\phi$ such that
$$u=\nabla^\perp \phi\,,\quad \int_{\mathbb{T}^2} \phi\,  \mathrm{d}x=0\,.$$

Integrating \eqref{psi-c} over $\mathbb T^2$ and using the zero mean property of $\psi$, the divergence free condition on $u$, and periodicity, we obtain
\begin{align*}
c(t)=\int_{\mathbb{T}^2} \p_t\psi+{u}\cdot\na\psi- B   u_2\, \mathrm{d}x=
-\int_{\mathbb{T}^2}  B   u_2\, \mathrm{d}x=
-\int_{\mathbb{T}^2}  B   \p_1\phi\, \mathrm{d}x= 0\,.
\end{align*}
Hence \eqref{psi-c} becomes
\begin{equation*}
\p_t\psi+{u}\cdot\na\psi\;=\; B   u_2\,.
\end{equation*}

\subsection{Energy norms}
Let
$s\in\mathbb{N}$ with $ s\geq 5$.
We introduce
the energy $\mathcal{E}_s$  and
the weak dissipative energy $\mathcal{B}_s$ for system \eqref{s} by
% for magnetic field  by
\begin{align*}
\mathcal{E}_s(t):
=&\;\max_{0\le\tau\le t}\big(\|{u}(\tau)\|_{H^s}^2+\|{h}(\tau)\|_{H^s}^2\big)
+\int_0^t\|\na{u}(\tau)\|_{H^s}^2\;\mathrm{d}\tau\,,\\
\mathcal{B}_s(t):=&\;\int_0^t\|\p_1{h}(\tau)\|_{H^{s-1}}^2\;\mathrm{d}\tau\,.
\end{align*}
The energies $\mathcal E_k$ and $\mathcal B_k$ for $0\le k<s$ are defined by replacing $s$ with $k$ in the formulas above.
Next, we introduce the anisotropic temporal weighted energy $\mathcal{Q}_{k+1}$ with $1\le k\le s-1$,
and the weak dissipative energy $\mathcal{A}_{k+1}$ with $0\le k\le s-2$
 by
\begin{align*}
\mathcal{Q}_{k+1}(t):=&\;\max_{0\le\tau\le t}\Big((s+\tau)^{s-k}\big(\|\p_1{u}(\tau)\|_{H^{k}}^2+\|\p_1{h}(\tau)\|_{H^{k}}^2\big)\Big)+\int_0^t(s+\tau)^{s-k}\|\na \p_1{u}(\tau)\|_{H^{k}}^2\;\mathrm{d}\tau\,,\\
\mathcal{A}_{k+1}(t):=&\; \int_0^t(s+\tau)^{s-1-k}\| \p_1{h}(\tau)\|_{H^k}^2\;\mathrm{d}\tau\,.
\end{align*}
We in addition introduce the lower--order temporal weighted energy $\mathcal{F}_k$ ($1\le k\le s-1$)
for the velocity field by
\begin{align*}
\mathcal{F}_k(t):=&\; \max_{0\le\tau\le t}\big((s+\tau)^{s-k}\|{u}(\tau)\|_{H^k}^2\big)
+\int_0^t(s+\tau)^{s-k}\|\na {u}(\tau)\|_{H^k}^2\;\mathrm{d}\tau\,,
\end{align*}
and the $L^2$ norm for the potential
of the magnetic field by
\begin{align*}
    \mathcal{D}(t)\;:=\;\max_{0\le\tau\le t}\|{\psi}(\tau)\|_{L^2}^2\,.
\end{align*}

In the sequel, we only prove the estimates for $\mathcal E_s,\mathcal B_s,\mathcal Q_s,\mathcal Q_2,\mathcal A_1$, and $\mathcal F_1$. The remaining intermediate energies follow by Sobolev interpolation and H\"older's inequality. The temporal weights are compatible with these interpolations by their definitions.

\subsection{Energy ansatz}

The proof of the local well-posedness of the system \eqref{s} is standard, and is therefore omitted.
The maximal existence time of the solutions depends on the size
of the Sobolev norm of the initial data.
To extend the local solution to be a global one, we derive a time uniform \textit{a priori} estimate for \eqref{s} .
In the remaining part of this paper, we shall establish the following \textit{a priori} energy estimate.
\begin{lemma}\label{energy-ansatz}
Let $s\ge5$. Assume that the conditions of Theorem \ref{thm} hold.
Let $(u,h)$ be a sufficiently
regular solution of \eqref{ns} on $[0,T^*]$ with $T^*>0$.
For all $0\leq t \leq T^*$, there holds
\begin{align}
&\mathcal{E}_{s}(t)+\mathcal{B}_{s}(t)\;\lesssim\;\mathcal{E}_{s}(0) +\big(\mathcal{E}_{s}^\frac{1}{2}(t)+\mathcal{D}^\frac{1}{2}(t)\big)
\big(\mathcal{E}_{s}(t)+\mathcal{B}_{s}(t)\big) \notag\\
&\qquad\qquad +\big(\mathcal{E}_{s}(t)+\mathcal{D}(t)\big)
\mathcal{E}^{\frac{s-3}{2(s-2)}}_{s}(t) \mathcal{Q}^{\frac{1}{2(s-2)}}_{2}(t)
%\mathcal{E}^\frac{1}{4}_{s}(t)\mathcal{Q}^\frac{1}{4}_{s-2}(t)
\,,\label{1}\\
&\mathcal{Q}_{s}(t)\;\lesssim\;\mathcal{E}_{s}(0)
+\big(\mathcal{E}_{s}(t)+\mathcal{D}(t)\big)
\mathcal{E}^{\frac{s-3}{2(s-2)}}_{s}(t) \mathcal{Q}^{\frac{1}{2(s-2)}}_{2}(t) \notag\\
&\qquad\;+\big(\mathcal{Q}^\frac{1}{2}_{s}(t)+\mathcal{E}^\frac{1}{2}_{s}(t)+\mathcal{D}^\frac{1}{2}(t)\big)
\big(\mathcal{E}_{s}(t)+\mathcal{B}_{s}(t) +\mathcal{F}_{1}(t)+\mathcal{A}_{1}(t)+\mathcal{Q}_{2}(t)+\mathcal{Q}_{s}(t) \big)\,,\label{2}
\end{align}
%For the temporal weighted energies, there hold
and
\begin{align}
&\mathcal{Q}_{2}(t)+\mathcal{A}_{1}(t)+\mathcal{F}_{1}(t)\;\lesssim\;\mathcal{E}_{2}(0)
+\big(\mathcal{E}_{s}(t)+\mathcal{D}(t)\big)
\mathcal{E}^{\frac{s-3}{2(s-2)}}_{s}(t) \mathcal{Q}^{\frac{1}{2(s-2)}}_{2}(t) \notag\\
&\qquad\;+\big(\mathcal{E}^\frac{1}{2}_{s}(t)+\mathcal{D}^\frac{1}{2}(t)\big)
\big(\mathcal{E}_{s}(t)+\mathcal{B}_{s}(t) +\mathcal{F}_{1}(t)+\mathcal{A}_{1}(t)+\mathcal{Q}_{2}(t)\big)\,,\label{3}\\
&\mathcal{F}_{1}(t)\;\lesssim\;\mathcal{E}_{1}(0)
+\big(\mathcal{E}_{s}(t)+\mathcal{D}(t)\big)
\mathcal{E}^{\frac{s-3}{2(s-2)}}_{s}(t) \mathcal{Q}^{\frac{1}{2(s-2)}}_{2}(t) \notag\\
&\qquad\;+\big(\mathcal{E}^\frac{1}{2}_{s}(t)+\mathcal{D}^\frac{1}{2}(t)\big)
\big(\mathcal{E}_{s}(t)+\mathcal{B}_{s}(t) +\mathcal{F}_{1}(t)+\mathcal{A}_{1}(t)+\mathcal{Q}_{2}(t)\big)\,.\label{4}
\end{align}
For the potential of the magnetic field, there holds
\begin{align}
\mathcal{D}(t)\;\lesssim\;\mathcal{E}_0(0)+\mathcal{F}_{1}(t)\,.\label{5}
\end{align}
\end{lemma}
We then use Lemma~\ref{energy-ansatz} to prove Theorem \ref{thm}.
% Deletion reason: A stable cross-reference replaces the manually typed lemma number.
\begin{proof}[Proof of Theorem \ref{thm}]
The local well-posedness of \eqref{MHD-shear-Euler} in $H^s$ is standard for $s\ge3$. By approximation, we may perform the following estimates for local solutions. We define the total energy by
\begin{align*}
\mathbb E(t):={}&\mathcal E_s(t)+\mathcal B_s(t)
+\mathcal Q_s(t)+\mathcal Q_2(t)+\mathcal A_1(t)
+\mathcal F_1(t)+\mathcal D(t).
\end{align*}
Summing \eqref{1}--\eqref{5}, absorbing the linear terms $\mathcal F_1$ and $\mathcal D$ on the right into the left-hand side where necessary, and using Young's inequality for the fractional powers give
\begin{align}\label{total-E}
\mathbb E(t)\le C_0\mathcal E_s(0)+C_1\mathbb E^{3/2}(t),
\end{align}
where $C_0,C_1>0$ depend only on $s,m,L$.
%Indeed, the exponent relation
%\[
%1+\frac{s-3}{2(s-2)}+\frac{1}{2(s-2)}=\frac32
%\]
%shows that the mixed term is also dominated by $\mathbb E^{3/2}$ after Young's inequality.

By \eqref{bh} with $t=0$ and $\|\psi(0)\|_{L^2}\lesssim\|b^0\|_{L^2}$, we have $\mathcal E_s(0)\lesssim\epsilon$. The initial weighted energies contain only fixed powers of $s$, and hence \eqref{ii} yields
\begin{align*} %\label{initial-E}
\mathbb E(0)+C_0\mathcal E_s(0)\le C_2\epsilon.
\end{align*}
Choose $\delta_0\in(0,1]$ such that $C_1\sqrt{\delta_0}\le\frac12$, and then choose $\epsilon_0>0$ so small that
\begin{align*} %\label{bootstrap-data}
C_2\epsilon_0<\frac{\delta_0}{4},
\qquad 2C_0\mathcal E_s(0)<\frac{\delta_0}{2}.
\end{align*}
For $0<\epsilon\le\epsilon_0$, suppose $\mathbb E(t)<\delta_0$ on a maximal local interval. Then \eqref{total-E} implies
\[
\mathbb E(t)\le C_0\mathcal E_s(0)+\frac12\mathbb E(t),
\qquad\text{and hence}\qquad
\mathbb E(t)\le2C_0\mathcal E_s(0)<\frac{\delta_0}{2}.
\]
Since $\mathbb E$ is continuous and nondecreasing in $t$, this strict improvement allows the bootstrap bound to be continued for as long as the local solution exists. Consequently, $\mathbb E(t)\le C\epsilon$ uniformly in time.

The comparison estimate \eqref{bh} and the uniform bound on $\mathcal D$ now give
\[
\sup_{t\ge0}\big(\|u(t)\|_{H^s}^2+\|b(t)\|_{H^s}^2\big)
+\int_0^\infty\|\na u(\tau)\|_{H^s}^2\,\mathrm d\tau\le C\epsilon.
\]
This uniform $H^s$ bound extends the local solution and yields global existence by the standard continuation argument. Finally, the estimates for $\mathcal Q_2,\mathcal Q_s,\mathcal A_1,\mathcal F_1,\mathcal B_s$, $\mathcal D$ and \eqref{bh1}, together with interpolation for the intermediate indices, imply \eqref{asymp1} and \eqref{asymp2}. Uniqueness follows from the local well-posedness theory. This completes the proof of Theorem~\ref{thm}.
\end{proof}
We then use Theorem \ref{thm} to prove Proposition~\ref{thm-original}.
\begin{proof}[Proof of Proposition \ref{thm-original}]
Apply Theorem~\ref{thm} to the Galilean transformed system with the
mean zero initial velocity $u^0-U$ and the initial magnetic perturbation
$b^0(x)=H^0(x)-(B_0(x_2),0)^\top$. The transformation
\[
(t,x)\longmapsto(t,x-Ut)
\]
is invertible on $\mathbb T^2$ and preserves all spatial Sobolev norms.
The representation of $(\tilde u,\tilde H,\tilde p)$ and the definitions
of $\tilde b,\tilde\psi,\tilde h$ therefore give
\eqref{original-energy}--\eqref{original-potential} directly from the
corresponding estimates in Theorem~\ref{thm}. Uniqueness and the smooth
persistence statement likewise follow from the transformed system.
\end{proof}

\section{Preliminary estimates}
%\subsection{Several preliminary estimates}
We first show some Poincar\'{e} inequalities.
\begin{lemma}
Let $(u,b)$ be a sufficiently regular solution of system $\eqref{MHD-shear-Euler}$ on $[0,T]$.
%If the condition \eqref{i-2} is satisfied,
Then for any $t\in [0,T]$, there hold
\begin{align}
&\|{u}(t)\|_{L^2}\;\le\;\frac{1}{2\pi}\|\na{u}(t)\|_{L^2}\,,\label{Pu-ie}\\
&\|u_2(t)\|_{L^2}\;\lesssim\;\|\p_1 {u}(t)\|_{L^2}\,.\label{Pu}
\end{align}
If the condition $\eqref{i-3}$ is satisfied, then for any $t\in [0,T]$, there holds
\begin{align}
\|b_2(t)\|_{L^2}\;&\lesssim\;\|\p_1 {b}_2(t)\|_{L^2}\,,\label{Pb2}\\
\|b_2(t)\|_{H^s}\;&\lesssim\;\|\p_1 {b}(t)\|_{H^{s-1}},\,\, s\geq 1\,.\label{Pb3}
\end{align}
\end{lemma}
\begin{proof}
By integration by parts and the periodic boundary condition, we have
\begin{align*}
&\frac{\mathrm{d}}{\mathrm{d}t}\int_{\mathbb{T}^2}{u}(t)\;\mathrm{d}x\;=\;\int_{\mathbb{T}^2}\big(\Delta u-\na p+\na\cdot(-{u}\otimes{u}+{b}\otimes{b})+\p_1( B   b)+b_2( B  ',0)^\top\big)(t)\;\mathrm{d}x\;=\;\textbf{0}\,, \\
&\frac{\mathrm{d}}{\mathrm{d}t}\int_{\mathbb{T}}b_2(t)\;\mathrm{d}x_1
\;=\;\int_{\mathbb{T}}\big(\na\cdot(-{u} b_2+{b} u_2)+\p_1(Bu_2)\big)(t)\;\mathrm{d}x_1\;=\;0\,.
\end{align*}
Hence \eqref{i-2} and \eqref{i-3} imply that
\begin{align}\label{int-zero}
\int_{\mathbb{T}^2}{u}(t)\;\mathrm{d}x\;=\textbf{0},\quad\;\int_{\mathbb{T}}b_2(t)\;\mathrm{d}x_1\;=\;0\,.
\end{align}
By the Poincar\'{e} inequality on the two dimensional torus $\mathbb{T}^2$, we derive \eqref{Pu-ie}.
% Deletion reason: The compound adjective is hyphenated.
Next, by the divergence free property of ${u}$ and ${b}$, we have
\begin{align*}
\|u_2(t)\|_{L^2}^2\;\le&\;\frac{1}{4\pi^2}(\|\p_1 u_2(t)\|^2_{L^2}+\|\p_2 u_2(t)\|^2_{L^2}) \;= \; \frac{1}{4\pi^2} \|\p_1 {u}(t)\|^2_{L^2}\,.
\end{align*}
This yields \eqref{Pu}.

Finally, \eqref{Pb2} follows from $\eqref{int-zero}_2$ and
the Poincar\'{e} inequality on the one dimensional torus.
% Deletion reason: The compound adjective is hyphenated.
For \eqref{Pb3}, by using $\eqref{MHD-shear-Euler}_3$, we have
\begin{align*}
\|b_2(t)\|_{H^s}\;&\lesssim\; \|b_2(t)\|_{L^2}+\|\nabla  b_2(t)\|_{H^{s-1}}
\lesssim
\|\p_1 {b}(t)\|_{H^{s-1}}.
\end{align*}
This ends the proof of the lemma.
\end{proof}

\begin{lemma}
Let $I$ denote $\mathbb{T}$ or $\mathbb{R}$, and let $\Omega$ denote $\mathbb{T}\times I$.
% Deletion reason: The imperative let requires base-form verbs, and the second clause needs a conjunction.
For any functions $g_1(x)$, $g_2(x)$ and $d(x_2)$ satisfying
$g_1,\,\p_1g_1,\, g_2,\p_1g_2 \in L^2(\Omega)$ and $d \in L^\infty(I)$, there holds
\begin{align}
\int_{\mathbb{T}\times I}g_1(x)d(x_2) \p_1 g_2(x)\;\mathrm{d}x\;\le\;\frac{1}{2\pi}\|d\|_{L^\infty(I)}\|\p_1 g_1\|_{L^2(\Omega)}\|\p_1 g_2\|_{L^2(\Omega)}\,. \label{P2}
\end{align}
\end{lemma}
\begin{proof}
For almost every \(x_2\in I\), expand \(g_j\) $(j=1,2)$ in the
periodic variable \(x_1\):
%We begin by writing the the Fourier series expansions for $g_1(x)$ and $g_2(x)$ with respect to the first spatial variable $x_1$:
\begin{align*}
g_j(x_1,x_2)\;&=\;\sum_{k\in\mathbb{Z}}\hat{g}_{j,k}(x_2) e^{2\pi ik x_1}, \,\,
\hat{g}_{j,k}(x_2)= \int_{\mathbb{T}} g_j(x_1,x_2) e^{-2\pi ik x_1} \mathrm{d}x_1,
% Deletion reason: The Fourier coefficient in x1 is obtained by integrating over the one-dimensional periodic variable only, not over Omega.
\,\, j=1,2\,.
\end{align*}
%By the Cauchy inequality and the H\"{o}lder inequality,
By using Parseval's identity in the first variable, we calculate
% Deletion reason: The standard name is Parseval's identity.
\begin{align*}
&\;\int_{\mathbb{T}\times I}g_1(x_1,x_2)d(x_2) \p_1 g_2(x_1,x_2)\;\mathrm{d}x\\
&\le\;\int_{I}|d(x_2)|\Big( \sum_{k\in\mathbb{Z}}|\hat{g}_{1,k}(x_2)||2\pi k \hat{g}_{2,k}(x_2)|\Big)\;\mathrm{d}x_2 \\
&\le\;\frac{1}{2\pi}\int_{I}|d(x_2)|\Big(\sum_{k\in\mathbb{Z}}|2\pi k \hat{g}_{1,k}(x_2)|^2\Big)^\frac{1}{2}\Big(\sum_{k\in\mathbb{Z}}|2\pi k \hat{g}_{2,k}(x_2)|^2\Big)^\frac{1}{2}\;\mathrm{d}x_2 \\
&=\;\frac{1}{2\pi}\int_{I}|d(x_2)|\|\p_1 g_1(\cdot,x_2)\|_{L^2_{x_1}}\|\p_1 g_2(\cdot,x_2)\|_{L^2_{x_1}}\;\mathrm{d}x_2 \\
&\le\;\frac{1}{2\pi}\|d\|_{L^\infty_{x_2}}\|\p_1 g_1\|_{L^2_x}\|\p_1 g_2\|_{L^2_x}\,,
\end{align*}
which yields \eqref{P2}.
\end{proof}

All energy norms of the system are expressed in terms of $(u,h)$ rather than $(u,b)$.
The next lemma shows that the Sobolev norms of the magnetic field $b$  are bounded by those of $h$ up to the tail $\|\psi(t)\|_{L^2}$, and likewise for $\p_1{b}$  by $\p_1{h}$.
\begin{lemma}
Let $k$ be an integer with $0\leq k \leq s$. Under the assumptions $\eqref{xi-pi}$ and \eqref{xi-deri}, there holds
% Deletion reason: The original phrase omits the article and the subject k.
\begin{align}
\|\nabla^k b_1 (t)\|_{L^2}\;\lesssim&\; \| h (t)\|_{H^k}+\| \psi(t)\|_{L^2}\,. \label{bh}
\end{align}
Furthermore, under the condition \eqref{i-3}, for $0\leq j \leq s-1$, $j\in\mathbb{Z}$, there holds
\begin{align}
\|\p_1{h}(t)\|_{H^j} \;\lesssim\;
\|\p_1{b}(t)\|_{H^j}\;\lesssim\;\|\p_1{h}(t)\|_{H^j}\,.\label{bh1}
\end{align}
\end{lemma}
\begin{proof}
We first show \eqref{bh}.
For $k=0$, the identity $b_2=h_2$ and \eqref{b} give
\[
\|b_1\|_{L^2}\le\|h_1\|_{L^2}+\|B'B^{-1} \psi\|_{L^2}
\lesssim\|h\|_{L^2}+\|\psi\|_{L^2}.
\]
For $k\ge1$, since $\psi$ has zero mean and $\na\psi=(-b_1,h_2)^\top$,
\begin{align*}%\label{psi-Hk}
\|\psi\|_{H^k}
\lesssim\|\psi\|_{L^2}+\|\na\psi\|_{H^{k-1}}
\lesssim\|\psi\|_{L^2}+\|b_1\|_{H^{k-1}}+\|h_2\|_{H^{k-1}}.
\end{align*}
For every positive integer $k$, the Leibniz's rule yields
%and the regularity of $a$ therefore yield,
\begin{align*}
&\|\na^k b_1\|_{L^2}
\lesssim\|h\|_{H^k}+\|\psi\|_{H^k}\\
&\lesssim\|h\|_{H^k}+\|\psi\|_{L^2}+\|b_1\|_{H^{k-1}}
\lesssim\|h\|_{H^k}+\|\psi\|_{L^2}+\| \nabla^{k-1} b_1\|_{L^2}.
\end{align*}
Thus \eqref{bh} follows by induction on $k$.

We now turn to the proof of \eqref{bh1}. We first show
\begin{align}
\|\p_1{b}(t)\|_{H^j}\;\lesssim\;\|\p_1{h}(t)\|_{H^j}\,.\label{bh1-}
\end{align}
For $j=0$, we use $\p_1\psi=b_2=h_2$, the identity \eqref{b}, \eqref{Pb2} and the Poincar\'e inequality to obtain
\begin{align*}
\|\p_1b_1\|_{L^2}
&\lesssim\|\p_1h_1\|_{L^2}+\|b_2\|_{L^2}
\lesssim\|\p_1h_1\|_{L^2}+\|\p_1b_2\|_{L^2}
\sim \|\p_1h\|_{L^2}.
\end{align*}
For $j\ge1$, differentiating $b_1=h_1-B'B^{-1}\psi$ in $x_1$ and applying \eqref{Pb3} give
\begin{align*}
&\|\p_1b_1\|_{H^j}
\lesssim\|\p_1h_1\|_{H^j}+\|b_2\|_{H^j}\\
&\lesssim\|\p_1h_1\|_{H^j}
+\|\p_1b_1\|_{H^{j-1}}+\|\p_1h_2\|_{H^{j-1}}
\lesssim\|\p_1h\|_{H^j}+\|\p_1b_1\|_{H^{j-1}}.
\end{align*}
Then induction on $j$ proves \eqref{bh1-}.
The reverse inequality of \eqref{bh1-} is proved similarly and the details are omitted.
\end{proof}

Finally, we recall some commutator estimates.
\begin{lemma}
 Let $k\in\mathbb{N}$. For any functions $v_1(x), v_2(x) \in H^k(\mathbb{T}^2)\cap L^\infty(\mathbb{T}^2)$, there holds
\begin{align}
\|v_1 v_2\|_{H^k}\;\lesssim\;\|v_1\|_{L^\infty}\|v_2\|_{H^k}+\|v_2\|_{L^\infty}\|v_1\|_{H^k}\,. \label{C1}
\end{align}
Furthermore, if $k\ge2$, then there holds
\begin{align}
\|v_1 v_2\|_{H^k}\;\lesssim\;\|v_1\|_{H^k}\|v_2\|_{H^k}\,. \label{C2}
\end{align}
\end{lemma}
\begin{proof}
    The proof of \eqref{C1} is standard and follows from the Leibniz rule and the Gagliardo-Nirenberg inequality. For example, see Lemma X4 in \cite{C}. By the Sobolev embedding theorem, we further derive \eqref{C2}.
\end{proof}
We denote the commutator by
\begin{align*}
[\p, v_1] v_2=\p( v_1  v_2 )- v_1  \p v_2 \,.
\end{align*}
\begin{lemma}
Let $k\in\mathbb N$ with $k\ge1$ and $\alpha=(\alpha_1,\alpha_2)\in\mathbb{N}^2$ with $ |\alpha|\leq k$.
%Let $\alpha\in\mathbb{N}^2$ is a multi-index and $|\alpha|\le s$.
For any
%two--dimensional vector
functions %$v_1(x)$ and $v_2(x)$ satisfying
 $v_1,\, v_2 \in H^k(\mathbb{T}^2)\cap L^\infty(\mathbb{T}^2)$, there holds
\begin{align}
\|[\p^\alpha,v_1] v_2\|_{L^2}\;\lesssim\;\|v_1\|_{H^3}\|v_2\|_{H^{k-1}}+\|v_1\|_{H^k}\|v_2\|_{H^2}\,. \label{C3}
\end{align}
Furthermore, if $k\ge3$, then there holds
\begin{align}
\|[\p^\alpha,v_1] v_2\|_{L^2}\;\lesssim\;\|v_1\|_{H^k}\|v_2\|_{H^{k-1}}\,. \label{C4}
\end{align}
\end{lemma}
\begin{proof}
Expanding the commutator by Leibniz's rule and applying \eqref{C1}, we obtain
    \begin{align*}
        \|[\p^\alpha,v_1] v_2\|_{L^2}\;&\le\;\sum_{\alpha=\beta+\gamma,\, 1\le|\beta|\le|\alpha|}\|\p^\beta{v_1}\cdot\p^{\gamma}{v_2}\|_{L^2} \\
        &\lesssim\;\|\na v_1\|_{L^\infty}\|\na^{\le|\alpha|-1} v_2\|_{L^2}+\|\na^{\le|\alpha|} v_1\|_{L^2}\|v_2\|_{L^\infty}\,.
    \end{align*}
Then \eqref{C3} and \eqref{C4} follow from the above inequality and the Sobolev inequalities.
\end{proof}

\section{Linear energy estimates}
In this section, we first present the $L^2$ estimate for the potential of the magnetic field.
 Then we study the energy estimate for the linear system \eqref{s}.
Due to the presence of the linear commutator generated by $\partial_2$ but not by $\partial_1$,
the linear energy estimate is delicate.
By using an iteration procedure, we absorb these commutators by the lower-order energy together with the $\partial_1$-energy already obtained.
% Deletion reason: Theses is a misspelling of these.

\subsection{Energy estimate for magnetic potential}
Taking the $L^2$ inner product of \eqref{psi} with $\psi$, by integration by parts and the divergence free property of ${u}$, we have
\begin{align} \label{psi-est}
\frac{1}{2}\frac{\mathrm{d}}{\mathrm{d}t}\|\psi(t)\|_{L^2}^2\;=\;\int_{\mathbb{T}^2} B   u_2\psi\;\mathrm{d}x\;\le\;\| B  \|_{C^0}\|u_2(t)\|_{L^2}\|\psi(t)\|_{L^2}\,.
\end{align}
%Consequently, after dividing by $\|\psi(t)\|_{L^2}$ at nonzero values,
%% and using continuity at zeros,
Note that by using \eqref{Pu-ie},
\begin{align*}
\int_0^t\|u_2(\tau)\|_{L^2}\,\mathrm d\tau
&\lesssim\left(\int_0^t(s+\tau)^{s-1}\|\na u(\tau)\|_{H^1}^2\,\mathrm d\tau\right)^{1/2}
\left(\int_0^t(s+\tau)^{-(s-1)}\,\mathrm d\tau\right)^{1/2} \\
&\lesssim\mathcal F_1^{1/2}(t).
\end{align*}
% and the $L_t^1$ integrable property of $\na{u}$,
Hence integrating in time on \eqref{psi-est} over $[0,t]$, we obtain
\begin{align*}
\|\psi(t)\|^2_{L^2}\;\leq\;\|\psi(0)\|^2_{L^2}+
\int_0^t \| B  \|_{C^0}\|\psi(\tau)\|_{L^2} \|u_2(\tau)\|_{L^2}\mathrm{d}\tau
\;\lesssim\;\|b(0)\|^2_{L^2}+\mathcal{D}^\frac{1}{2}(t) \mathcal{F}_{1}^\frac{1}{2}(t)\,.
\end{align*}
Here we have used $\|\psi(0)\|_{L^2}\lesssim\|b^0\|_{L^2}$.
For the above expression, taking the supremum over $0\le t\le T$, then using H\"older inequality yields \eqref{5}.

\subsection{Linear higher-order energy estimates}
We show the higher-order energy estimate for the linear system \eqref{s}.
\begin{lemma} \label{Lem-high-est}
Let $s\ge5$. Assume that the conditions of Theorem \ref{thm} hold.
Let $(u,h)$ be a sufficiently
regular solution of \eqref{ns} on $[0,T]$.
For $1\le k\leq s$, there holds
% Deletion reason: The conditional construction does not require then, and the revised wording gives a complete clause.
    \begin{align*}
   \mathcal{E}_k(T)+\mathcal{B}_k(T)\;\lesssim\;\mathcal{E}_k(0)+\sup_{0\leq t\leq T}\int_0^t (I_N+R_N)(\tau)\;\mathrm{d}\tau\,,
    \end{align*}
    where
    \begin{align*}
        I_N(t)\;:=&\;\sum_{|\alpha|\le s}\Big|\int_{\mathbb{T}^2}(\p^\alpha f_u\cdot\p^\alpha{u}+\p^\alpha f_h\cdot\p^\alpha{h})\;\mathrm{d}x\Big|\,, \\
        R_N(t)\;:=&\;\Big|\int_{\mathbb{T}^2}f_u\cdot B  ^{-1}\p_1{h}\;\mathrm{d}x\Big|+\Big|\int_{\mathbb{T}^2}{u}\cdot B  ^{-1}\p_1 f_h\;\mathrm{d}x\Big| \\
        &\;+\sum_{1\le|\alpha|\le s-1}\Big(\Big|\int_{\mathbb{T}^2}\p^\alpha(-f_u+\na p_N)\cdot\p^\alpha\p_1{h}\;\mathrm{d}x\Big|+\Big|\int_{\mathbb{T}^2}\p^\alpha{u}\cdot \p^\alpha\p_1 f_h\;\mathrm{d}x\Big|\Big)\,.
    \end{align*}
\end{lemma}
\begin{proof}

We prove this lemma by induction.

\textbf{Step 0: Estimate for $\mathcal{E}_0$.}

It is standard to obtain that
\begin{align}
    \mathcal{E}_0(T)\;\lesssim\mathcal{E}_0(0)+\sup_{0\leq t\leq T} \int_0^t I_N(\tau)\;\mathrm{d}\tau\,.\label{E0}
\end{align}

\textbf{Step 1: Estimates for  $\mathcal{E}_1$ and $\mathcal{B}_1$.}

\textbf{Estimate for ${\mathcal B}_1$.}
Taking the $L^2$ inner product of the first equation of system \eqref{s} with $ B  ^{-1}\p_1{h}$, by integration by parts and the divergence free property of $ B  ^{-1}h$, we have
\begin{align}
\int_{\mathbb{T}^2}|\p_1 h|^2\;\mathrm{d}x \;=&\;\int_{\mathbb{T}^2}(\p_t{u}-\Delta{u}-f_u)\cdot B  ^{-1}\p_1{h}\;\mathrm{d}x\; =:\;R_1^0(t)+R_2^0(t)+R_3^0(t)\,. \label{B1-i}
\end{align}
For $R_1^0$, integration by parts with respect to $t$ and $x_1$ gives
\begin{align*}
R_1^0(t)\;=&\;\frac{\mathrm{d}}{\mathrm{d}t}\Big(\int_{\mathbb{T}^2}{u}\cdot{ B  ^{-1}}\p_1{h}\;\mathrm{d}x\Big)+\int_{\mathbb{T}^2}|\p_1 u|^2  \;\mathrm{d}x
+\int_{\mathbb{T}^2}\p_1 u\cdot{ B  ^{-1}}f_h\;\mathrm{d}x\,.
\end{align*}
Integrating in time over $[0,t]$ yields
\begin{align*}
\int_0^t R_1^0(\tau)\;\mathrm{d}\tau\;\le&\;m^{-1} \big(\mathcal{E}_0^\frac{1}{2}(t)\mathcal{E}_1^\frac{1}{2}(t)+\mathcal{E}_0^\frac{1}{2}(0)\mathcal{E}_1^\frac{1}{2}(0)\big)+\;\mathcal{E}_0(t)+\int_0^t R_N(\tau)\;\mathrm{d}\tau\,.
\end{align*}
For $R_2^0$, we have
\begin{align*}
\int_0^t R_{2}^0(\tau)\;\mathrm{d}\tau\;\le\;m^{-1}\int_0^t\|\Delta{u}(\tau)\|_{L^2}\|\p_1{h}(\tau)\|_{L^2}\;\mathrm{d}\tau \;\le\;m^{-1}\mathcal{E}_1^\frac{1}{2}(t){\mathcal B}_1^\frac{1}{2}(t)\,.
\end{align*}
Integrating \eqref{B1-i} in time over $[0,t]$, using the
preceding estimates, and then taking the
supremum over $0\le t\le T$, we derive
\begin{align*}
\mathcal{B}_1(T)\;\le&\;m^{-1}\big(\mathcal E_0^\frac{1}{2}(T)\mathcal E_{1}^\frac{1}{2}(T)+\mathcal E_0^\frac{1}{2}(0)\mathcal E_{1}^\frac{1}{2}(0)+\mathcal E_{1}^\frac{1}{2}(T)\mathcal{B}_1^\frac{1}{2}(t)\big)+
\mathcal E_0(T)+\sup_{0\leq t\leq T} \int_0^t R_N(\tau)\;\mathrm{d}\tau\,.
\end{align*}
By \eqref{E0} and the Young's inequality, we arrive at
\begin{align}
{\mathcal B}_1(T)\;\lesssim\;\mathcal{E}_1(0)+\mathcal E_{1}(T)
+\sup_{0\leq t\leq T} \int_0^t(I_N+R_N)(\tau)\;\mathrm{d}\tau\,.\label{B1-m}
\end{align}

\textbf{Estimate for $\mathcal E_{1}$.}
Applying $\nabla$ to system \eqref{s}, then
taking the $L^2$ inner product of the first equation with $\nabla u$, and of the second equation with $\nabla h$, respectively. Integration by parts yields
\begin{align}
	&\frac{1}{2}\frac{\mathrm{d}}{\mathrm{d}t}\big(\|\nabla{u}(t)\|_{L^2}^2+\|\nabla{h}(t)\|_{L^2}^2\big)+\|\na^2{u}(t)\|_{L^2}^2 \notag\\
	&=\;\int_{\mathbb{T}^2}\big(\nabla( B  \p_1{h})\cdot\nabla{u}+\nabla( B  \p_1{u})\cdot\nabla{h}\big)\;\mathrm{d}x \notag\\
	&\quad\;+\int_{\mathbb{T}^2}(\nabla f_u\cdot\nabla{u}+\nabla f_h\cdot\nabla{h})\;\mathrm{d}x\,.\label{E1-i}
\end{align}
For the second line of \eqref{E1-i}, note that
\begin{align*}
	&\int_{\mathbb{T}^2}( B  \p_1 \nabla{h}\cdot\nabla{u}+ B  \p_1 \nabla{u}\cdot\nabla{h})\;\mathrm{d}x
	=\int_{\mathbb{T}^2}\p_1( B  \nabla{h}\cdot\nabla{u})\;\mathrm{d}x =0\,.
\end{align*}
Thus, by using \eqref{P2} and integration by parts, we obtain
\begin{align*}
	&\int_{\mathbb{T}^2}\big(\nabla( B  \p_1{h})\cdot\nabla{u}
	+\nabla( B  \p_1{u})\cdot\nabla{h}\big)\;\mathrm{d}x \notag\\
	&=\;\int_{\mathbb{T}^2}( B  '\p_1{h}\cdot\p_2{u}+ B  '\p_1{u}\cdot\p_2{h})\;\mathrm{d}x \notag\\
	&=\;\int_{\mathbb{T}^2}(2 B  '\p_1{h}\cdot\p_2{u}+ B  ''u\cdot\p_1 h) \;\mathrm{d}x \notag\\
	&\leq\; (2\| B  '\|_{L^\infty}+\frac{1}{2\pi}\| B  ''\|_{L^\infty})\|\p_1{h}(t)\|_{L^2}\|\na{u}(t)\|_{L^2}\,.
\end{align*}
Integrating in time over $[0,t]$ on both sides of \eqref{E1-i}, using the
preceding estimates and then taking the supremum over $0\le t\le T$ yields
\begin{align}
	\mathcal E_{1}(T)\;\le\;\mathcal E_{1}(0)+2(2\| B  '\|_{L^\infty}+\frac{1}{2\pi}\| B  ''\|_{L^\infty})\mathcal E_0^\frac{1}{2}(T)\mathcal B_1^\frac{1}{2}(T)+2\sup_{0\leq t\leq T} \int_0^t I_N(\tau)\;\mathrm{d}\tau\,.\label{E1-m}
\end{align}
Inserting \eqref{E1-m} into \eqref{B1-m}, by \eqref{E0} and the Young's inequality, we arrive at
\begin{align*}
\mathcal B_1(T)+\mathcal E_{1}(T)\;\lesssim\;
\mathcal{E}_{1}(0)+\sup_{0\leq t\leq T} \int_0^t(I_N+R_N)(\tau)\;\mathrm{d}\tau\,.
\end{align*}

\textbf{Step 2: Estimates for ${\mathcal E}_{k}$ and ${\mathcal B}_{k}$ with $2\leq k \leq s$.}

\textbf{Estimate for ${\mathcal B}_{k}$.}
Let $\alpha=(\alpha_1,\alpha_2)\in\mathbb{N}^2$ with $1\leq |\alpha|\leq k-1$.
Applying $\p^\alpha=\p_1^{\alpha_1}\p_2^{\alpha_2}$ onto the first equation of \eqref{s}, then taking the $L^2$ inner product with $\p^\alpha\p_1{h}$ yield
\begin{align}
\int_{\mathbb{T}^2}\p^\alpha( B  \p_1{h})\cdot\p^\alpha\p_1{h}\;\mathrm{d}x \;=&\;\int_{\mathbb{T}^2}(\p^\alpha\p_t{u}-\p^\alpha\Delta{u}+\p^\alpha\na p_L)\cdot\p^\alpha\p_1{h}\;\mathrm{d}x \notag\\
&\quad+\int_{\mathbb{T}^2}\p^\alpha(-f_u+\na p_N)\cdot\p^\alpha\p_1{h}\;\mathrm{d}x\,.\label{Bk-i}
\end{align}
By the H\"{o}lder inequality and the Young's inequality, we have
\begin{align*}
&\int_{\mathbb{T}^2}\p^\alpha( B  \p_1{h})\cdot\p^\alpha\p_1{h}\;\mathrm{d}x \notag\\
&=\;\int_{\mathbb{T}^2} \big( B   |\p_1\p^\alpha h|^2+
\sum_{k_1=1}^{\alpha_2}C_{\alpha_2}^{k_1} B  ^{(k_1)}\p_1\p_1^{\alpha_1}\p_2^{\alpha_2-k_1}{h} \cdot\p_1\p^\alpha {h} \big)\;\mathrm{d}x \\
&\ge\;(m-\tilde{\epsilon})\|\p_1\p^\alpha{h}(t)\|_{L^2}^2
-\tilde{C}\|\p_1{h}(t)\|_{H^{k-2}}^2\,,
\end{align*}
where $0<\tilde\epsilon<m$ is fixed (for example, $\tilde\epsilon=m/2$) and $\tilde{C}>0$ is a constant depending on $L$ and $\tilde{\epsilon}$.
Next, we estimate the first three terms on the right--hand side of \eqref{Bk-i}. For the first term on the right--hand side of \eqref{Bk-i}, by integration by parts with respect to $t$, we have
\begin{align*}
&\int_{\mathbb{T}^2}\p^\alpha\p_t{u}\cdot\p^\alpha\p_1{h}\;\mathrm{d}x \notag\\
&=\;\frac{\mathrm{d}}{\mathrm{d}t}\Big(\int_{\mathbb{T}^2}\p^\alpha{u}\cdot \p^\alpha\p_1{h}\;\mathrm{d}x\Big)
-\int_{\mathbb{T}^2}\p^\alpha{u}\cdot\p^\alpha\p_1( B  \p_1{u}
+f_{h})\;\mathrm{d}x \\
&=:\;R_{1}^1(t)+R_{2}^1(t)+R_{3}^1(t)\,.
\end{align*}
For $R_{1}^1$, we have
\begin{align*}
\int_0^t R_{1}^1(\tau)\;\mathrm{d}\tau\;\le\;\mathcal E_{k-1}^\frac{1}{2}(t)\mathcal E_{k}^\frac{1}{2}(t)+\mathcal E_{k-1}^\frac{1}{2}(0)\mathcal E_{k}^\frac{1}{2}(0)\,.
\end{align*}
For $R_{2}^1$, integration by parts with respect to $x_1$ gives
\begin{align*}
\int_0^t R_{2}^1(\tau)\;\mathrm{d}\tau\;=&\;\int_0^t \int_{\mathbb{T}^2}\p_1 \p^\alpha{u}\cdot\p^\alpha( B  \p_1{u} )\;\mathrm{d}x \mathrm{d}\tau
\;\lesssim\; L \mathcal E_{k-1}(t)\,.
\end{align*}
For the second term on the right--hand side of \eqref{Bk-i}, we have
\begin{align*}
\int_0^t \int_{\mathbb{T}^2}(-\p^\alpha\Delta{u})\cdot\p^\alpha\p_1{h}\;\mathrm{d}x\mathrm{d}\tau\;\le&\;\mathcal E_{k}^\frac{1}{2}(t)\mathcal B_{k}^\frac{1}{2}(t)\,.
\end{align*}
For the third term on the right--hand side of \eqref{Bk-i}, by the $L^2$ boundedness of Riesz transformation, we have
\begin{align*}
\int_{\mathbb{T}^2}\p^\alpha\na p_L\cdot\p^\alpha\p_1{h}\;\mathrm{d}x \;&=\;\int_{\mathbb{T}^2}\p^\alpha\na\Delta^{-1}(2 B  '\p_1 h_2)\cdot\p^\alpha\p_1{h}\;\mathrm{d}x \notag\\
&\lesssim\;L\|\p_1 h_2(t)\|_{H^{k-2}}\|\p_1\p^\alpha{h}(t)\|_{L^2}\,.
\end{align*}
Hence
\begin{align*}
\int_0^t \int_{\mathbb{T}^2}\p^\alpha\na p_L\cdot\p^\alpha\p_1{h}\;\mathrm{d}x\mathrm{d}\tau\;\lesssim\;L\mathcal B_{k-1}^\frac{1}{2}(t)\mathcal B_{k}^\frac{1}{2}(t)\,.
\end{align*}
Integrating in time over $[0,t]$ on both sides of \eqref{Bk-i},
using the preceding estimates and then taking the supremum over $0\le t\le T$, by the Young's inequality, we derive
\begin{align}
\mathcal B_{k}(T)\;\lesssim&\;
\mathcal E_{k}(0)+\mathcal B_{k-1}(T)+\mathcal E_{k} (T)
+\sup_{0\leq t\leq T} \int_0^t(I_N+R_N)(\tau)\;\mathrm{d}\tau\,.\label{Bk-m}
\end{align}

\textbf{Estimate for $\mathcal E_{k}$.}
Let $\alpha=(\alpha_1,\alpha_2)\in\mathbb{N}^2$ with $2\leq |\alpha|\leq k$. Applying $\p^\alpha=\p_1^{\alpha_1}\p_2^{\alpha_2}$ onto $\eqref{s}$,
then taking the $L^2$ inner product with $\p^\alpha u$ for the first equation and $\p^\alpha h$ for the second equation of system \eqref{s}, respectively. By integration by parts, we derive that
\begin{align}
&\frac{1}{2}\frac{\mathrm{d}}{\mathrm{d}t}\big(\|\p^\alpha{u}(t)\|_{L^2}^2
+\|\p^\alpha{h}(t)\|_{L^2}^2\big)+\|\na\p^\alpha{u}(t)\|_{L^2}^2 \notag\\
&=\int_{\mathbb{T}^2}\big(\p^\alpha( B  \p_1{h})\cdot\p^\alpha{u}+\p^\alpha( B  \p_1{u})\cdot\p^\alpha{h}\big)\;\mathrm{d}x \notag\\
&\quad+\int_{\mathbb{T}^2}(\p^\alpha{f}_u\cdot\p^\alpha{u}+\p^\alpha{f}_h\cdot\p^\alpha{h})\;\mathrm{d}x\,.\label{Ek-i}
\end{align}
Due to the periodic boundary condition, we have
\begin{align*}
\int_{\mathbb{T}^2}( B  \p_1\p^\alpha{h}\cdot\p^\alpha{u}
+ B  \p_1\p^\alpha{u}\cdot\p^\alpha{h})\;\mathrm{d}x\;=\;0\,.
\end{align*}
If $\alpha_2=0$, then the second line of \eqref{Ek-i} equals to zero.
If $\alpha_2\geq 1$, then by integration by parts,
% with respect to $x_1$ and $x_2$,
the second line of \eqref{Ek-i} becomes
\begin{align*}
&\int_{\mathbb{T}^2}\big(\p^\alpha( B  \p_1{h})\cdot\p^\alpha{u}
+\p^\alpha( B  \p_1{u})\cdot\p^\alpha{h}\big)\;\mathrm{d}x \notag\\
&=\;\sum_{k_1=1}^{\alpha_2}C_{\alpha_2}^{k_1}\int_{\mathbb{T}^2}
\big( B  ^{(k_1)}\p_1\p_1^{\alpha_1}\p_2^{\alpha_2-k_1}{h}\cdot\p^\alpha {u}+\;\p_2( B  ^{(k_1)}\p_1^{\alpha_1}\p_2^{\alpha_2-k_1}{u})\cdot\p_1\p_1^{\alpha_1}\p_2^{\alpha_2-1}{h}\big)\;\mathrm{d}x \\
&\lesssim \;L\|\p_1 h (t)\|_{H^{k-1}} \|\na u(t)\|_{H^{k-1}}\,.
\end{align*}
Hence
\begin{align*}
\int_0^t\int_{\mathbb{T}^2}\big(\p^\alpha( B  \p_1{h})\cdot\p^\alpha{u}
+\p^\alpha( B  \p_1{u})\cdot\p^\alpha{h}\big)\;\mathrm{d}x \mathrm{d}\tau \;
\lesssim\; L \mathcal{B}_{k}^{\frac12}(t)\mathcal{E}_{k-1}^{\frac12}(t)\,.
\end{align*}
Therefore, integrating in time over $[0,t]$ on both sides of \eqref{Ek-i},
using the preceding estimates and then taking the supremum over $0\le t\le T$ yields
\begin{align}
\mathcal E_{k}(T) \; \lesssim&\;\mathcal{E}_k(0)+\mathcal{B}_{k}^{\frac12}(T)\mathcal{E}_{k-1}^{\frac12}(T)
+\sup_{0\leq t\leq T}\int_0^t(I_N+R_N)(\tau)\;\mathrm{d}\tau\,.\label{Ek-m}
\end{align}
Inserting \eqref{Ek-m} into \eqref{Bk-m}, by the Young's inequality, we arrive at
\begin{align*}
\mathcal B_{k}(T)\;\lesssim&\;
\mathcal E_{k-1}(T)+\mathcal B_{k-1}(T) + \mathcal E_{k} (0)
+\sup_{0\leq t\leq T}\int_0^t(I_N+R_N)(\tau)\;\mathrm{d}\tau\,.
\end{align*}
Then, combined with \eqref{Ek-m}, we derive
\begin{align*}
\mathcal E_{k}(T)+\mathcal B_{k}(T)\;\lesssim&\;
\mathcal E_{k-1}(T)+\mathcal B_{k-1}(T) + \mathcal E_{k} (0)
+\sup_{0\leq t\leq T}\int_0^t(I_N+R_N)(\tau)\;\mathrm{d}\tau\,.
\end{align*}
By induction, we obtain that
\begin{align*}
\mathcal E_{k}(T)+\mathcal B_{k}(T)\;\lesssim&\;\mathcal{E}_k(0)
+\sup_{0\leq t\leq T}\int_0^t(I_N+R_N)(\tau)\;\mathrm{d}\tau\,,\,\, 1\leq k\leq s\,.
\end{align*}
This finishes the proof of Lemma~\ref{Lem-high-est}.
\end{proof}

\subsection{Temporal weighted linear energy estimates}
We establish the linear energy estimate for the linear system \eqref{s} with temporal weight.
\begin{lemma}  \label{Lem-low-est}
Let $s\ge5$. Assume that the conditions of Theorem \ref{thm} hold.
Let $(u,h)$ be a sufficiently regular solution of \eqref{ns} on $[0,T]$.
Then the following estimates hold
\begin{align}
%\mathcal{Q}_1(t)+
\mathcal{Q}_2(T)+\mathcal{A}_{1}(T)
\;\lesssim&\;\mathcal{E}_{2}(0)+\sup_{0\leq t\leq T}\int_0^t(I_N+R_N+V_N+K_N)(\tau)\;\mathrm{d}\tau\,,\label{QA}\\
\mathcal Q_{s}(T)\;\lesssim&\;\mathcal{E}_{s}(0)+\sup_{0\leq t\leq T}\int_0^t (I_N+R_N+V_N+K_N+M_N)(\tau)\;\mathrm{d}\tau\,,\label{Qs}\\
\mathcal F_{1}(T)\;\lesssim&\;\mathcal{E}_{1}(0)+\sup_{0\leq t\leq T}\int_0^t (I_N+R_N+V_N+K_N+J_N)(\tau)\;\mathrm{d}\tau\,,\label{F}
\end{align}
where
\begin{align*}
K_N(t)\;:=&\;\sum_{|\alpha|\le 1}\Big|(s+t)^{s-1}\int_{\mathbb{T}^2}(\p^\alpha\p_1 f_u\cdot\p^\alpha\p_1{u}+\p^\alpha\p_1 f_h\cdot\p^\alpha\p_1{h})\;\mathrm{d}x\Big|\,, \\
M_N(t)\;:=&\;\sum_{|\alpha|\le s-1}\Big|(s+t)\int_{\mathbb{T}^2}(\p^\alpha\p_1 f_u\cdot\p^\alpha\p_1{u}+\p^\alpha\p_1 f_h\cdot\p^\alpha\p_1{h})\;\mathrm{d}x\Big|\,, \\
V_N(t)\;:=&\;\Big|(s+t)^{s-1}\int_{\mathbb{T}^2}f_u\cdot{ B  ^{-1}}\p_1{h}\;\mathrm{d}x\Big|
+\Big|(s+t)^{s-1}\int_{\mathbb{T}^2}{u}\cdot{ B  ^{-1}}\p_1 f_h\;\mathrm{d}x\Big|, \\
J_N(t)\;:=&\;\sum_{|\alpha|\le 1}\Big|(s+t)^{s-1}\int_{\mathbb{T}^2}(\p^\alpha f_u\cdot\p^\alpha{u})\;\mathrm{d}x\Big|\,.
    \end{align*}
\end{lemma}
Note that the linear commutators arise when the $\p_2$ derivative falls on $ B  $,
we in addition introduce the following anisotropic energy norms:
\begin{align*}
	\mathcal{Q}_{2,0}(t)\;:= \sup_{0\leq \tau \leq t}
	&\;\sum_{k=1,2}
	\Big((s+\tau)^{s-1}\big(\|\p_1^k{u}(\tau)\|_{L^2}^2+\|\p_1^k{h}(\tau)\|_{L^2}^2\big) \\
	&\qquad \;+\int_0^t(s+\tau)^{s-1}\|\na\p_1^k{u}(\tau)\|_{L^2}^2\;\mathrm{d}\tau\Big)\,.
\end{align*}
\begin{proof}
\textbf{Step 1: Estimate for $\mathcal{Q}_{2,0}$.}

For $k=1,2$, applying $\p_1^k$ derivative onto system \eqref{s}. Taking the $L^2$ inner product with $\p_1^k{u}$ for the first equation and $\p_1^k{h}$ for the second equation of system \eqref{s}, respectively. Adding them up and multiplying the temporal weight $(s+t)^{s-1}$, by integration by parts,
% and the divergence free condition for ${u}$,
we have
\begin{align}
&\;\frac{1}{2}\frac{\mathrm{d}}{\mathrm{d}t}
\Big((s+t)^{s-1}\big(\|\p_1^k{u}(t)\|_{L^2}^2+\|\p_1^k{h}(t)\|_{L^2}^2\big)\Big)
+(s+t)^{s-1}\|\na\p_1^k{u}(t)\|_{L^2}^2 \notag\\
&=\;\frac{s-1}{2}(s+t)^{s-2}\big(\|\p_1^k{u}(t)\|_{L^2}^2+\|\p_1^k{h}(t)\|_{L^2}^2\big) \notag\\
&\quad \;+(s+t)^{s-1}\int_{\mathbb{T}^2}(\p_1^k f_u\cdot\p_1^k{u}+\p_1^k f_h\cdot\p_1^k{h})\;\mathrm{d}x\,.\label{Q0-i}
\end{align}
We estimate the second line of \eqref{Q0-i}.
Firstly, by using the one-dimensional Poincar\'e inequality in $x_1$, we estimate
\begin{align*}
\frac{s-1}{2}(s+t)^{s-2} \|\p_1^k{u}(t)\|_{L^2}^2\;
\leq\; \frac{1}{8\pi^2} (s+t)^{s-1} \|\p_1 \p_1^k{u}(t)\|_{L^2}^2\,.
\end{align*}
Next,  by the interpolation inequality, we derive that
\begin{align*}
&(s+t)^{s-2}\sum_{k=1,2} \|\p_1^k{h}(t)\|_{L^2}^2\;
\le\;(s+t)^{s-2}\|\p_1 h(t)\|_{H^1}^2 \\
&\;\le\;\big((s+t)^{s-1}\|\p_1{h}(t)\|_{L^2}^2\big)^{\frac{s-2}{s-1}}
\big(\|\p_1{h}(t)\|^2_{H^{s-1}}\big)^{\frac{1}{s-1}} \,.
\end{align*}
Hence
\begin{align*}
 \int_0^t \frac{s-1}{2}(s+\tau)^{s-2} \sum_{k=1,2} \|\p_1^k{h}(\tau)\|_{L^2}^2\;\mathrm{d}\tau\;\le\;
 \frac{s-1}{2}\mathcal A_{1}^\frac{s-2}{s-1}(t)\mathcal{B}_s^\frac{1}{s-1}(t) \,.
\end{align*}
Thus, integrating in time over $[0,t]$ on both sides of \eqref{Q0-i}
and then taking the supremum over $0\le t\le T$, by using the preceding estimates, we get
\begin{align}
\mathcal{Q}_{2,0}(T)\;\le&\;\mathcal{E}_2(0)
+(s-1)\mathcal A_{1}^\frac{s-2}{s-1}(T)\mathcal{B}_s^\frac{1}{s-1}(T)
+2\sup_{0\leq t\leq T} \int_0^t K_N(\tau)\;\mathrm{d}\tau\,. %\; k\geq 2\,.
\label{Qk0}
\end{align}

\textbf{Step 2: Estimate for $\mathcal{Q}_{2}$}

Let $\alpha=(\alpha_1,\alpha_2)\in\mathbb{N}^2$ with $ |\alpha|\leq 1$.
Applying $\p_1\p^\alpha$ derivative onto \eqref{s}, taking the $L^2$ inner product with $\p_1\p^\alpha{u}$ for the first equation and $\p_1\p^\alpha{h}$ for the second equation of system \eqref{s}, respectively. Adding them up and multiplying the temporal weight $(s+t)^{s-1}$, we have
\begin{align}
&\frac{1}{2}\frac{\mathrm{d}}{\mathrm{d}t}\Big((s+t)^{s-1}\big(\|\p^\alpha\p_1{u}(t)\|_{L^2}^2
+\|\p^\alpha\p_1{h}(t)\|_{L^2}^2\big)\Big)
+(s+t)^{s-1}\|\na\p^\alpha\p_1{u}(t)\|_{L^2}^2 \notag\\
&=\;\frac{s-1}{2}(s+t)^{s-2}\big(\|\p^\alpha\p_1{u}(t)\|_{L^2}^2+\|\p^\alpha\p_1{h}(t)\|_{L^2}^2\big) \notag\\
&\quad+(s+t)^{s-1}\int_{\mathbb{T}^2}\big(\p^\alpha\p_1( B  \p_1{h})\cdot\p^\alpha\p_1{u}+\p^\alpha\p_1( B  \p_1{u})\cdot\p^\alpha\p_1{h}\big)\;\mathrm{d}x \notag\\
&\quad+(s+t)^{s-1}\int_{\mathbb{T}^2}(\p^\alpha\p_1 f_u\cdot\p^\alpha\p_1{u}+\p^\alpha\p_1 f_h\cdot\p^\alpha\p_1{h})\;\mathrm{d}x\,.\label{L21-i}
\end{align}
Since the case $\alpha_2=0$ is considered in Step 1, we only need to consider the case $\alpha_2=1$.
% Deletion reason: The idiom is need to consider, and only one case remains.
The second line of \eqref{L21-i}
%in the estimate for $\mathcal{Q}_{k,1}$
is estimated along the same way as that for $\mathcal{Q}_{k,0}$ ($k=1,2$): %Indeed,
\begin{align*}
\frac{s-1}{2}\int_0^t (s+\tau)^{s-2} \|\p_1\p^\alpha {u}(\tau)\|_{L^2}^2 \;\mathrm{d}\tau\;
&\le\; \frac{1}{8\pi^2} \int_0^t  (s+\tau)^{s-1} \|\p_1^2 \p^\alpha {u}(\tau)\|_{L^2}^2 \;\mathrm{d}\tau\,,\\
\frac{s-1}{2}\int_0^t (s+\tau)^{s-2}\|\p_1\p^\alpha {h}(\tau)\|_{L^2}^2\;\mathrm{d}\tau\;
&\le\; \frac{s-1}{2}\mathcal A_{1}^\frac{s-2}{s-1}(t)\mathcal{B}_s^\frac{1}{s-1}(t) \,.
\end{align*}
Now we treat the third line of \eqref{L21-i}.
We first note that
\begin{align*}
	\int_{\mathbb{T}^2}( B  \p_1^2\p^\alpha{h}\cdot\p_1\p^\alpha{u}
	+ B  \p_1^2\p^\alpha{u}\cdot\p_1\p^\alpha{h})\;\mathrm{d}x\;=\;0\,.
\end{align*}
If $\alpha_2=1$, then $\alpha_1=0$. Integration by parts yields
\begin{align*}
&(s+t)^{s-1}\int_{\mathbb{T}^2}\big(\p_1\p_2( B  \p_1{h})\cdot \p_1\p_2{u}
+\p_1\p_2( B  \p_1{u})\cdot\p_1\p_2{h}\big)\;\mathrm{d}x \notag\\
&=\;(s+t)^{s-1}\int_{\mathbb{T}^2}( B  '\p_1^2{h}\cdot \p_1 \p_2{u}
+ B  '\p_1^2{u}\cdot\p_1\p_2{h})\;\mathrm{d}x \notag\\
&=\;(s+t)^{s-1}\int_{\mathbb{T}^2}\big(- B  '\p_1{h}\cdot \p_1^2\p_2{u}
-\p_2( B  '\p_1^2{u})\cdot\p_1{h}\big)\;\mathrm{d}x \notag\\
&\le\;(s+t)^{s-1} \|\p_1h (t)\|_{L^2}\big(2\| B  '\|_{L^\infty} \|\na\p_1^2u(t)\|_{L^2}+\| B  ''\|_{L^\infty} \|\na\p_1u(t)\|_{L^2}\big)\,.
\end{align*}
Hence for the third line of \eqref{L21-i}, integrating in time over $[0,t]$ yields
\begin{align*}
&\Big| \int_0^t(s+\tau)^{s-1}\int_{\mathbb{T}^2}\big(\p^\alpha( B  \p_1^2{h})\cdot \p_1\p^\alpha{u}
+\p^\alpha( B  \p_1^2{u})\cdot\p_1\p^\alpha{h}\big)\;\mathrm{d}x \mathrm{d}\tau \Big|\;
\lesssim\;\mathcal{A}_{1}^{\frac12}(t)\mathcal{Q}_{2,0}^{\frac12}(t)\,.
\end{align*}
Therefore, integrating \eqref{L21-i} in time over $[0,t]$,
taking the supremum over $0\le t\le T$, by using the preceding estimates,
and combining with \eqref{Qk0}, we obtain
\begin{align}
\mathcal{Q}_{2}(T)\;\lesssim&\;\mathcal{E}_2(0)
+\mathcal A_{1}^\frac{s-2}{s-1}(T)\mathcal{B}_s^\frac{1}{s-1}(T)
+\mathcal Q_{2,0}^\frac{1}{2}(T)\mathcal{A}_{1}^\frac{1}{2}(T)
+\sup_{0\leq t\leq T}\int_0^t K_N(\tau)\;\mathrm{d}\tau\,,\label{Q21}
\end{align}

\textbf{Step 3: Estimate for ${\mathcal A}_1$.}

Taking the $L^2$ inner product of $\eqref{s}_1$ with $ B  ^{-1}\p_1{h}\, (s+t)^{s-1}$, by integration by parts and the divergence free of $ B  ^{-1}h$, we derive
\begin{align}
	(s+t)^{s-1}\int_{\mathbb{T}^2}|\p_1{h}|^2\;\mathrm{d}x \;=&\;(s+t)^{s-1}\int_{\mathbb{T}^2}(\p_t{u}-\Delta{u}-f_u)\cdot B  ^{-1}\p_1{h}\;\mathrm{d}x \notag\\
	=&:\;V_1^0(t)+V_2^0(t)+V_3^0(t)\,.\label{A0-i}
\end{align}
For $V^0_{1}$, by integration by parts with respect to $t$ and $x_1$, we have
\begin{align*}
V_1^0(t)\;=&\;\frac{\mathrm{d}}{\mathrm{d}t}\Big((s+t)^{s-1}\int_{\mathbb{T}^2}{u}\cdot B  ^{-1}\p_1{h}\;\mathrm{d}x\Big)
-(s-1)(s+t)^{s-2}\int_{\mathbb{T}^2}{u}\cdot B  ^{-1}\p_1{h}\;\mathrm{d}x \\
	&\;+(s+t)^{s-1}\int_{\mathbb{T}^2}\p_1{u}\cdot B  ^{-1}( B  \p_1{u}+f_h)\;\mathrm{d}x \\
	=&:\;V_{11}^0(t)+V_{12}^0(t)+V_{13}^0(t)\,.
\end{align*}
For $V_{11}^0$, by using \eqref{P2}, integrating in time over $[0,t]$ yields
\begin{align*}
	\int_0^t V_{11}^0(\tau)\;\mathrm{d}\tau\;
\le&\;\frac{1}{2\pi m}
\big((s+t)^{s-1}\|\p_1{u}(t)\|_{L^2}\|\p_1{h}(t)\|_{L^2}+\|\p_1{u}(0)\|_{L^2}\|\p_1{h}(0)\|_{L^2}\big) \\
\le&\;\frac{1}{2\pi m}\big(\mathcal Q_{2}(t) +\mathcal E_1(0)\big)\,.
\end{align*}
For $V_{12}^0$, by using \eqref{P2}, integrating in time over $[0,t]$ yields
\begin{align*}
	\int_0^t V_{12}^0(\tau)\;\mathrm{d}\tau\;\le&\;\frac{s-1}{2\pi m}\int_0^t(s+\tau)^{-1} (s+\tau)^{s-1}\|\p_1{u}(\tau)\|_{L^2}\|\p_1{h}(\tau)\|_{L^2}\;\mathrm{d}\tau \\
	\le&\;\frac{s-1}{4\pi^2 m}\int_0^t(s+\tau)^{s-1}\|\p^2_1{u}(\tau)\|_{L^2}\|\p_1{h}(\tau)\|_{L^2}\;\mathrm{d}\tau \\
	\le&\;\frac{s-1}{4\pi^2 m}\mathcal Q_{2}^\frac{1}{2}(t){\mathcal A}_1^\frac{1}{2}(t)\,.
\end{align*}
For $V_{13}^0$, by using \eqref{P2}, integrating in time over $[0,t]$ gives
\begin{align*}
	\int_0^t V_{13}^0(\tau)\;\mathrm{d}\tau\;
\le&\;\int_0^t(s+\tau)^{s-1}\|\p_1{u}(\tau)\|^2_{L^2}\;\mathrm{d}\tau+\int_0^t V_N(\tau)\;\mathrm{d}\tau \\
	\le&\;\frac{1}{4\pi^2}\mathcal Q_{2}(t)+\int_0^t V_N(\tau)\;\mathrm{d}\tau\,.
\end{align*}
For $V_2^0$, by \eqref{P2}, integrating in time over $[0,t]$ yields
\begin{align*}
	\int_0^t V_{2}^0(\tau)\;\mathrm{d}\tau\;\le&\;\frac{1}{2\pi m}
\int_0^t(s+\tau)^{s-1}\|\p_1\Delta {u}(\tau)\|_{L^2}
\|\p_1{h}(\tau)\|_{L^2}\;\mathrm{d}\tau\\
	\le&\;\frac{1}{2\pi m}\mathcal Q_{2}^\frac{1}{2}(t)
{\mathcal A}_1^\frac{1}{2}(t)\,.
\end{align*}
Therefore, integrating \eqref{A0-i} in time over $[0,t]$,
taking the supremum over $0\le t\le T$ and combining the above estimates implies that
\begin{align}
{\mathcal A}_{1}(T)\;\lesssim\;\mathcal{E}_1(0)+\mathcal Q_{2}(T)+
 \sup_{0\leq t\leq T}\int_0^t V_N(\tau)\;\mathrm{d}\tau\,.\label{A1}
\end{align}

\textbf{Step 4: Iteration}

By using \eqref{Qk0}, \eqref{Q21} and \eqref{A1}, we summarize
\begin{align}
\mathcal{Q}_{2,0}(T)\;\lesssim &\;\mathcal{E}_2(0)
+\mathcal A_{1}^\frac{s-2}{s-1}(T)\mathcal{B}_s^\frac{1}{s-1}(T)
+\sup_{0\leq t\leq T}\int_0^t K_N(\tau)\mathrm{d}\tau\,,
\label{Q20-}\\
\mathcal{Q}_{2}(T)\;\lesssim&\;\mathcal{E}_2(0)
+\mathcal A_{1}^\frac{s-2}{s-1}(T)\mathcal{B}_s^\frac{1}{s-1}(T)
+\mathcal Q_{2,0}^\frac{1}{2}(T)\mathcal{A}_{1}^\frac{1}{2}(T)
+\sup_{0\leq t\leq T}\int_0^t K_N(\tau)\;\mathrm{d}\tau\,,
\label{Q21-}\\
{\mathcal A}_{1}(T)\;\lesssim&\;\mathcal{E}_1(0)+\mathcal Q_{2}(T)
+\sup_{0\leq t\leq T}\int_0^t V_N(\tau)\;\mathrm{d}\tau\,.\label{A1-}
\end{align}
Inserting \eqref{A1-} into \eqref{Q20-} and \eqref{Q21-}, and then substituting the resulting estimate for $\mathcal Q_2$ into that for $\mathcal Q_{2,0}$, by using Young's inequality and Lemma~\ref{Lem-high-est}, we obtain
\begin{align}\label{Q20-est}
{\mathcal Q}_{2,0}(T)\;
\lesssim&\;\mathcal E_{2}(0)+\sup_{0\leq t\leq T}\int_0^t (I_N+R_N+K_N+V_N)(\tau)\;\mathrm{d}\tau\,.
\end{align}
Inserting \eqref{Q20-est} into \eqref{Q21-}, we then derive from
\eqref{Q21-}, \eqref{A1-} and  Lemma \ref{Lem-high-est} that
\begin{align*}
{\mathcal Q}_{2}(T)+{\mathcal A}_{1}(T)\;
\lesssim&\;\mathcal E_{2}(0)+\sup_{0\leq t\leq T}\int_0^t (I_N+R_N+K_N+V_N)(\tau)\;\mathrm{d}\tau\,.
\end{align*}
%Inserting the above inequality into \eqref{Q1}
This yields \eqref{QA}.

\textbf{Step 5: Estimate for $\mathcal{Q}_s$.}

Let $\alpha=(\alpha_1,\alpha_2)\in\mathbb{N}^2$ with $ |\alpha|\leq s-1$.
Applying $\p_1\p^\alpha$ derivative onto \eqref{s}, taking the $L^2$ inner product with $\p_1\p^\alpha{u}$ for the first equation and $\p_1\p^\alpha{h}$ for the second equation of system \eqref{s}, respectively. Adding them up and multiplying the temporal weight $(s+t)$, we have
\begin{align}
&\frac{1}{2}\frac{\mathrm{d}}{\mathrm{d}t}\Big((s+t)\big(\|\p^\alpha\p_1{u}(t)\|_{L^2}^2+\|\p^\alpha\p_1{h}(t)\|_{L^2}^2\big)\Big)
+(s+t)\|\na\p^\alpha\p_1{u}(t)\|_{L^2}^2 \notag\\
&=\;\frac{1}{2}\big(\|\p^\alpha\p_1{u}(t)\|_{L^2}^2+\|\p^\alpha\p_1{h}(t)\|_{L^2}^2\big) \notag\\
&\quad+(s+t)\int_{\mathbb{T}^2}\big(\p^\alpha\p_1( B  \p_1{h})\cdot\p^\alpha\p_1{u}+\p^\alpha\p_1( B  \p_1{u})\cdot\p^\alpha\p_1{h}\big)\;\mathrm{d}x \notag\\
&\quad+(s+t)\int_{\mathbb{T}^2}(\p^\alpha\p_1 f_u\cdot\p^\alpha\p_1{u}+\p^\alpha\p_1 f_h\cdot\p^\alpha\p_1{h})\;\mathrm{d}x\,.\label{LQ1-i}
\end{align}
Similar to Step 1, we estimate
\begin{align*}
\frac{1}{2} \|\p_1\p^\alpha{u}(t)\|_{L^2}^2\;
&\leq\; \frac{1}{8\pi^2}\|\nabla \p_1\p^\alpha u(t)\|_{L^2}^2\,,\\
\frac{1}{2}\int_0^t
\|\p_1\p^\alpha {h}(\tau)\|_{L^2}^2 \;\mathrm{d}\tau\;
&\leq\;\frac{1}{2} \mathcal{B}_{s}(t) \,.
\end{align*}
Now we treat the third line of \eqref{LQ1-i}.
We first note that
%Due to the periodic boundary condition, we have
\begin{align*}
	\int_{\mathbb{T}^2}( B  \p_1^2\p^\alpha{h}\cdot\p_1\p^\alpha{u}
	+ B  \p_1^2\p^\alpha{u}\cdot\p_1\p^\alpha{h})\;\mathrm{d}x\;
	%=\;\int_{\mathbb{T}^2}\p_1( B  \p_2^{k}{h}\cdot\p_2^{k}{u})\;\mathrm{d}x\;
	=\;0\,.
\end{align*}
Hence for $\alpha=(\alpha_1,\alpha_2)$, we have
\begin{align*}
&(s+t)\int_{\mathbb{T}^2}\big(\p^\alpha\p_1( B  \p_1{h})\cdot\p^\alpha\p_1{u}+\p^\alpha\p_1( B  \p_1{u})\cdot\p^\alpha\p_1{h}\big)\;\mathrm{d}x \notag\\
&=(s+t)\int_{\mathbb{T}^2}\sum_{1\leq i\leq \alpha_2} C_{\alpha_2}^i
\p_2^i B   \Big( -\p_1^{\alpha_1+1}\p_2^{\alpha_2-i} h \cdot \p_1^2 \p^\alpha u
+\p_1^{\alpha_1+2}\p_2^{\alpha_2-i} u \cdot \p_1 \p^\alpha h
\Big) \mathrm{d}x \notag\\
&\lesssim (s+t) \| \p_1 h(t)\|_{H^{s-2}} \| \p_1^2 u(t)\|_{H^{s-1}}\\[-4mm]\\
&\lesssim \big( (s+t)^{s-1}\| \p_1 h(t)\|^2_{L^2}\big)^{\frac{1}{2(s-1)}} \| \p_1 h(t)\|^{\frac{s-2}{s-1}}_{H^{s-1}}
\big( (s+t)\| \p_1^2 u(t)\|^2_{H^{s-1}}\big)^{\frac12}\,.
\end{align*}
Hence for the third line of \eqref{LQ1-i}, integrating in time over $[0,t]$ yields
\begin{align*}
&\int_0^t(s+\tau)\int_{\mathbb{T}^2}\big(\p^\alpha( B  \p_1^2{h})\cdot \p_1\p^\alpha{u}
+\p^\alpha( B  \p_1^2{u})\cdot\p_1\p^\alpha{h}\big)\;\mathrm{d}x \mathrm{d}\tau \;
\lesssim\;\mathcal{A}_1^{\frac{1}{2(s-1)}}(t)
\mathcal{B}_s^{\frac{s-2}{2(s-1)}}(t) \mathcal{Q}_s^{\frac12}(t)\,.
\end{align*}
Therefore, integrating \eqref{LQ1-i} in time over $[0,t]$,
taking the supremum over $0\le t\le T$, by using the preceding estimates,
we obtain
\begin{align*}
\mathcal{Q}_{s}(T)\;\lesssim&\;\mathcal{E}_s(0)
+\mathcal{B}_s(T)+\mathcal{A}_1^{\frac{1}{2(s-1)}}(T)
\mathcal{B}_s^{\frac{s-2}{2(s-1)}}(T) \mathcal{Q}_s^{\frac12}(T)
+\sup_{0\leq t\leq T} \int_0^t M_N(\tau)\;\mathrm{d}\tau\,. %\label{Q21}
\end{align*}
Inserting the obtained estimate for $\mathcal{B}_s(T),\, \mathcal{A}_1(T)$ into the above expression yields
\begin{align*}%\label{Qs-est}
\mathcal{Q}_{s}(T)\;\lesssim&\;\mathcal{E}_s(0)
+\sup_{0\leq t\leq T} \int_0^t (I_N+R_N+V_N+K_N+M_N)(\tau)\;\mathrm{d}\tau\,.
\end{align*}
This finishes the proof of \eqref{Qs}.

\textbf{Step 6: Estimate for $\mathcal{F}_1$.}

Taking the $H^1$ inner product of $\eqref{s}_1$ with ${u}\, (s+t)^{s-1}$,
we have
\begin{align}
&\;\frac{1}{2}\frac{\mathrm{d}}{\mathrm{d}t}\big((s+t)^{s-1}\| {u}(t)\|_{H^1}^2\big)+(s+t)^{s-1}\|\na {u}(t)\|_{H^1}^2 \notag\\
&=\;\frac{s-1}{2}(s+t)^{s-2}\| {u}(t)\|_{H^1}^2 +(s+t)^{s-1}\big( ( B  \p_1{h}),{u}\big)_{H^1}
+(s+t)^{s-1}\big(f_u, {u}\big)_{H^1}\,. \label{F1-i}
\end{align}
For the first linear term on the right--hand side of \eqref{F1-i}, by using \eqref{Pu-ie}, we have
\begin{align*}
\frac{s-1}{2}(s+t)^{s-2}\| {u}(t)\|_{H^1}^2
\le\;\frac{1}{8\pi^2}(s+t)^{s-1}\|\na{u}(t)\|_{H^1}^2\,.
\end{align*}
For the second linear term on the right--hand side of \eqref{F1-i}, by using integration by parts, we estimate
\begin{align*}
(s+t)^{s-1}\big( ( B  \p_1{h}),{u}\big)_{H^1}
\;\leq\; \frac14(s+t)^{s-1}\| \na {u}\|^2_{H^1}+C  (s+t)^{s-1}\| \p_1 {h}\|^2_{L^2}\,.
%=&:\;J^1_1+J^1_2+J^1_3.\label{F11-i}
\end{align*}
Hence, integrating in time over $[0,t]$ on both sides of \eqref{F1-i},
taking the supremum over $0\le t\le T$, and by using the preceding estimates,
we obtain
\begin{align*}
\mathcal F_{1}(T)\;\lesssim\;\mathcal{E}_{1}(0)+\mathcal{A}_{1}(T)
+\sup_{0\leq t\leq T} \int_0^t J_N(\tau)\;\mathrm{d}\tau\,.
\end{align*}
By using the obtained linear estimate for $\mathcal{A}_1$ in \eqref{QA}, we derive
\begin{align*}
\mathcal F_{1}(T)\;\lesssim\;\mathcal{E}_{1}(0)+\sup_{0\leq t\leq T} \int_0^t (I_N+R_N+V_N+K_N+J_N)(\tau)\;\mathrm{d}\tau\,.
\end{align*}
This finishes the proof of \eqref{F}.
\end{proof}

\section{Nonlinear energy estimates}
In this section, we study the estimates of the nonlinear terms for system \eqref{s}.
Building on the linear energy estimates for $(u,h)$ established in Lemma \ref{Lem-high-est}
and Lemma \ref{Lem-low-est}, we need to estimate $I_N(t)$, $R_N(t)$, $K_N(t)$, $M_N(t)$, $V_N(t)$, $J_N(t)$
 in these two lemmas.

\subsection{Estimate for $\sup_{0\leq t\leq T} \int_0^t I_N(\tau)\;\mathrm{d}\tau$}
Recalling that
\begin{align*}
I_N(t)\;=&\;\sum_{|\alpha|\le s}\Big| \int_{\mathbb{T}^2}(\p^\alpha f_u\cdot\p^\alpha{u}+\p^\alpha f_h\cdot\p^\alpha{h})\;\mathrm{d}x\Big|\, .
\end{align*}
We divide $I_N$ into the highest--order term $I_1$ and the lower-order derivative term $I_2$:
% Deletion reason: Lower-order is the correct singular compound modifier.
\begin{align*}
I_1(t):=\sum_{|\alpha|\leq s}\; \Big|\int_{\mathbb{T}^2}
({b}\cdot\na\p^\alpha{b})\cdot\p^\alpha{u}\;\mathrm{d}x
+ \int_{\mathbb{T}^2}
({b}\cdot\na \p^\alpha {u})\cdot\p^\alpha{h}\;\mathrm{d}x \Big|
\end{align*}
and
\begin{align*} %\label{I2}
I_2(t)\lesssim &\; \sum_{|\alpha|\leq s} \Big( \big(\| [\p^\alpha, u\cdot]\na u(t)\|_{L^2}+
\| [\p^\alpha, b\cdot]\na b(t)\|_{L^2}\big) \| u(t)\|_{H^{s}} \\\nonumber
&\quad\;+\big( \| [\p^\alpha, b\cdot]\nabla u(t)\|_{L^2}+\| [\p^\alpha,u\cdot]\nabla h(t)\|_{L^2} \big)
\| h (t)\|_{H^s} \Big)+\|f_r(t)\|_{H^s}\| h (t)\|_{H^s} \,. \nonumber
\end{align*}
Here we have used the commutator notation:
\begin{align*}
[\p^\alpha, v_1\cdot]\na v_2=\p^\alpha( v_1\cdot\na v_2 )- v_1\cdot  \na \p^\alpha v_2 \,.
\end{align*}
For $I_1$, recall that $h=b+({ B  '}{ B  }^{-1}\psi,0)^\top$ and note from \eqref{Pb2} that
% Deletion reason: The main clause requires the imperative recall rather than the participle recalling.
\begin{align*}
    \|\p_1\psi(t)\|_{H^{s}}=\|b_2(t)\|_{H^{s}}\le&\;\|b_2(t)\|_{L^{2}}+\|\p_1 b_2(t)\|_{H^{s-1}}+\|\p_2 b_2(t)\|_{H^{s-1}} \\
    \lesssim&\; \|\p_1 b(t)\|_{H^{s-1}}\lesssim \|\p_1 h(t)\|_{H^{s-1}}\,.
\end{align*}
Integration by parts therefore yields
\begin{align*}
I_1(t)=
&\; \sum_{|\alpha|\leq s} \Big|\int_{\mathbb{T}^2}
({b}\cdot\na\p^\alpha{b})\cdot\p^\alpha{u}\;\mathrm{d}x
+\int_{\mathbb{T}^2}
({b}\cdot\na \p^\alpha {u})\cdot\p^\alpha\big(b+({ B  '}{ B  }^{-1}\psi,0)^\top\big)\;\mathrm{d}x \Big|\,\\
=&\; \sum_{|\alpha|\leq s} \Big|\int_{\mathbb{T}^2}(b_1\p_1+b_2\p_2 ) \p^\alpha u_1\p^\alpha ({ B  '}{ B  }^{-1}\psi)\;\mathrm{d}x \Big|\,\\
=&\; \sum_{|\alpha|\leq s} \Big|\int_{\mathbb{T}^2}
\big(-\p_1b_1\p^\alpha u_1\p^\alpha ({ B  '}{ B  }^{-1}\psi)
-b_1  \p^\alpha u_1\p^\alpha ({ B  '}{ B  }^{-1}\p_1\psi)\notag\\
&\qquad+b_2\p_2\p^\alpha u_1\p^\alpha ({ B  '}{ B  }^{-1}\psi)\big)
\;\mathrm{d}x \Big|\,\\
\lesssim &\; \|\p_1 h(t)\|_{H^{s-1}} \| \nabla u(t)\|_{H^{s}}\notag\\
&\quad\cdot\big( \|\psi(t)\|_{L^2}+\|h(t)\|_{H^{s-1}} \big)\,.
\end{align*}
Hence
\begin{align*}
\sup_{0\leq t\leq T} \int_0^t I_1(\tau)\;\mathrm{d}\tau\;
\lesssim&\; \sup_{0\leq t\leq T} \int_0^t \|\p_1 h(\tau)\|_{H^{s-1}}\big(\|{h}(\tau)\|_{H^{s}}+\|{\psi}(\tau)\|_{L^2}\big)
\|\na{u}(\tau)\|_{H^{s}} \;\mathrm{d}\tau \notag \\
\lesssim&\; \max_{0\le\tau\le T} \big(\|h(\tau)\|_{H^{s}}+\|\psi(\tau)\|_{L^2} \big)
\int_0^T  \big(\| \nabla u(\tau)\|^2_{H^s}+\| \p_1 h(\tau)\|^2_{H^{s-1}}\big) \;\mathrm{d}\tau \\
\lesssim&\;\big(\mathcal{E}^\frac{1}{2}_{s}(T)+\mathcal{D}^\frac{1}{2}(T)\big)
\big(\mathcal{E}_{s}(T)+\mathcal{B}_{s}(T)\big)\,.
\end{align*}

Next, we estimate $I_2$. For $\alpha\in \mathbb{N}^2$ with $|\alpha|\leq s$,
\eqref{C2} and \eqref{C4} yield that
\begin{align*}
 \| [\p^\alpha, u\cdot]\na u(t)\|_{L^2}  &\lesssim \;   \|u(t)\|_{H^{s}}^2\,,\\
%\end{align*}
%\begin{align*}
\| [\p^\alpha, b\cdot]\nabla b(t)\|_{L^2}
&\le \; \| [\p^\alpha, b_1]\p_1 b(t)\|_{L^2}+\| [\p^\alpha, b_2]\p_2 b(t)\|_{L^2} \\
&\lesssim \;\|b_1(t)\|_{H^s} \|\p_1 b(t)\|_{H^{s-1}}+\|b_2(t)\|_{H^s} \|\p_2 b(t)\|_{H^{s-1}} \\
&\lesssim \;\big(\| h(t) \|_{H^s}+\| \psi(t) \|_{L^2}\big) \|\p_1 h(t)\|_{H^{s-1}}\,,
\end{align*}
and
\begin{align*}
\| [\p^\alpha, b\cdot]\nabla u(t)\|_{L^2}
&\le\;\| [\p^\alpha, b_1]\p_1 u(t)\|_{L^2}+\| [\p^\alpha, b_2]\p_2 u(t)\|_{L^2} \\
&\lesssim\; \|b_1(t)\|_{H^s} \|\p_1 u(t)\|_{H^{s-1}}+\|b_2(t)\|_{H^s} \|\na u(t)\|_{H^{s-1}}\\
&\lesssim\; \big(\| h(t) \|_{H^s}+\| \psi(t) \|_{L^2}\big)\|\p_1\nabla u(t)\|_{H^{s-2}}+\|\p_1 h(t)\|_{H^{s-1}} \|\na u(t)\|_{H^{s-1}}\,,
\end{align*}
given that $s\ge5$. Similarly, note from \eqref{Pu-ie} that
\begin{align*}
    \|u_2(t)\|_{H^{s}}\lesssim \| \na u_2(t) \|_{H^{s-1}}\lesssim \|\p_1 u(t)\|_{H^{s-1}}\lesssim \|\p_1\na u(t)\|_{H^{s-2}}\,.
\end{align*}
Hence for $s\ge3$, \eqref{C4} yields
\begin{align*}
\| [\p^\alpha, u\cdot]\nabla h(t)\|_{L^2}
&\le\; \| [\p^\alpha, u_1]\p_1 h(t)\|_{L^2}+\| [\p^\alpha, u_2]\p_2 h(t)\|_{L^2} \\
&\lesssim\; \|u_1(t)\|_{H^{s}} \|\p_1 h(t)\|_{H^{s-1}}+\|u_2(t)\|_{H^s} \|\p_2 h(t)\|_{H^{s-1}}\\
&\lesssim\; \|\na u(t)\|_{H^{s-1}} \|\p_1 h(t)\|_{H^{s-1}}+\|\p_1 \na u(t)\|_{H^{s-2 }} \| h(t)\|_{H^{s}}\,.
\end{align*}
Finally, for $s\ge2$, \eqref{C2} yields
\begin{align*}
\|f_r(t)\|_{H^s}\lesssim \|u_2(t)\|_{H^s}\|\psi(t)\|_{H^s}
\lesssim \|\p_1 \na u (t)\|_{H^{s-2}}\big( \|\psi(t)\|_{L^2}+\|h(t)\|_{H^{s-1}}\big)\,.
\end{align*}
 By the interpolation inequality, we have
% Deletion reason: The definite article is required before the named inequality.
\begin{align*}
&\|\na\p_1{u}(\tau)\|_{H^{s-2}}\;\le\;\|\na\p_1 {u}(\tau)\|^{\frac{s-3}{s-2} }_{H^{s-1}}
\|\na\p_1{u}(\tau)\|^{\frac{1}{s-2}}_{H^1}\,\\ \nonumber
&\;\le\;\big(\|\na {u}(\tau)\|_{H^{s}}^2\big)^{ \frac{s-3}{2(s-2)} }
\big( (s+\tau)^{s-1}\|\na\p_1{u}(\tau)\|_{H^1}^2\big)^{\frac{1}{2(s-2)}} (s+\tau)^{-\frac{s-1}{2(s-2)}}.
\end{align*}
Hence
\begin{align*}
&\sup_{0\leq t\leq T} \int_0^t I_2(\tau)\;\mathrm{d}\tau \\
&\lesssim\; \max_{0\le\tau\le T} \big(\|u(\tau)\|_{H^{s}}+\|h(\tau)\|_{H^{s}}+\|\psi(\tau)\|_{L^2} \big)
\int_0^T  \big(\| \nabla u(\tau)\|^2_{H^s}+\| \p_1 h(\tau)\|^2_{H^{s-1}} \big)\;\mathrm{d}\tau \\
&\quad+ \max_{0\le\tau\le T} \big(\|u(\tau)\|^2_{H^{s}}+\|h(\tau)\|^2_{H^{s}}+\|\psi(\tau)\|^2_{L^2} \big)
\int_0^T \| \nabla \p_1 u(\tau)\|_{H^{s-2}} \;\mathrm{d}\tau \\
&\lesssim\; \big( \mathcal{E}^{\frac12}_{s}(T)+\mathcal{D}^{\frac12}(T) \big)\big( \mathcal{E}_{s}(T)+\mathcal{B}_{s}(T) \big)
+\big( \mathcal{E}_{s}(T)+\mathcal{D}(T) \big) \mathcal{E}^{\frac{s-3}{2(s-2)}}_{s}(T) \mathcal{Q}^{\frac{1}{2(s-2)}}_{2}(T)\,.
\end{align*}
Consequently,
\begin{align*}
    &\sup_{0\leq t\leq T} \int_0^t I_N(\tau)\;\mathrm{d}\tau \\
    & \lesssim\; \big( \mathcal{E}^{\frac12}_{s}(T)+\mathcal{D}^{\frac12}(T) \big)\big( \mathcal{E}_{s}(T)+\mathcal{B}_{s}(T) \big) +\big( \mathcal{E}_{s}(T)+\mathcal{D}(T) \big) \mathcal{E}^{\frac{s-3}{2(s-2)}}_{s}(T) \mathcal{Q}^{\frac{1}{2(s-2)}}_{2}(T)\,.
\end{align*}

\subsection{Estimate for $\sup_{0\leq t\leq T}\int_0^t R_N(\tau)\;\mathrm{d}\tau$}

Recalling that
\begin{align*}
 R_N(t)\;=&\;\Big|\int_{\mathbb{T}^2}f_u\cdot B  ^{-1}\p_1{h}\;\mathrm{d}x\Big|+\Big|\int_{\mathbb{T}^2}{u}\cdot B  ^{-1}\p_1 f_h\;\mathrm{d}x\Big| \\
 &\;+\sum_{1\le|\alpha|\le s-1}\Big(\Big| \int_{\mathbb{T}^2}\p^\alpha(-f_u+\na p_N)\cdot\p^\alpha\p_1{h}\;\mathrm{d}x\Big|
 +\Big| \int_{\mathbb{T}^2}\p^\alpha{u}\cdot \p^\alpha\p_1 f_h\;\mathrm{d}x\Big|\Big)\,.
\end{align*}

Before estimating $R_N$, we recall the pressure equation that
\[
\Delta p_N=-\operatorname{div}(u\cdot\na u-b\cdot\na b).
\]
Since $\na\Delta^{-1}\operatorname{div}$ is a zero-order periodic Fourier multiplier, we have
\begin{align*} %\label{pN-est}
\|\na p_N\|_{H^{s-1}}
\lesssim\|u\cdot\na u\|_{H^{s-1}}+\|b\cdot\na b\|_{H^{s-1}}.
\end{align*}
Thus every pressure contribution in $R_N$ is controlled by the same terms as $f_u$.

We directly estimate
\begin{align*}
R_N(t)\lesssim &\;
\big( \| {u}\cdot\na{u}(t)\|_{H^{s-1}}+\| {b}\cdot\na{b}(t)\|_{H^{s-1}}\big) \| \p_1 h(t)\|_{H^{s-1}} \\
&\;+\| \p_1 u(t)\|_{H^{s-1}} \| f_h(t)\|_{H^{s-1}}\\
\lesssim &\; \| {b}\cdot\na{b}(t)\|_{H^{s-1}} \| \p_1 h(t)\|_{H^{s-1}} \\
&\; + \| \na{u}(t)\|_{H^{s-1}}^2
\big(\| u(t) \|_{H^{s}}+\| h(t)\|_{H^{s}} +\|\psi (t)\|_{L^2}\big)\,.
\end{align*}
Note from \eqref{C2} that
\begin{align*}
\| {b}\cdot\na{b}(t)\|_{H^{s-1}}\le\| b_1\p_1 b(t)\|_{H^{s-1}}+\|b_2\p_2 b(t)\|_{H^{s-1}}
\lesssim \big(\| h(t)\|_{H^{s}}+\| \psi(t)\|_{L^{2}}\big)\|\p_1 h(t)\|_{H^{s-1}}\,,
\end{align*}
given that $s\ge3$. Hence
\begin{align*}
&\sup_{0\leq t\leq T} \int_0^t R_N(\tau)\;\mathrm{d}\tau \\
&\lesssim\; \max_{0\le\tau\le T} \big(\|u(\tau)\|_{H^{s}}+\|h(\tau)\|_{H^{s}}+\|\psi(\tau)\|_{L^2} \big)
\int_0^T \big( \| \nabla u(\tau)\|^2_{H^s}+\| \p_1 h(\tau)\|^2_{H^{s-1}} \big)\;\mathrm{d}\tau \\
&\lesssim\; \big( \mathcal{E}^{\frac12}_{s}(T)+\mathcal{D}^{\frac12}(T) \big)\big( \mathcal{E}_{s}(T)+\mathcal{B}_{s}(T) \big)\,.
\end{align*}

\subsection{Estimates for $\sup_{0\leq t\leq T} \int_0^t K_N(\tau)\;\mathrm{d}\tau $ and $\sup_{0\leq t\leq T} \int_0^t M_N(\tau)\;\mathrm{d}\tau $}
Recalling that
\begin{align*}
K_N(t)\;=&\;\sum_{|\alpha|\le 1}\Big|(s+t)^{s-1}\int_{\mathbb{T}^2}(\p^\alpha\p_1 f_u\cdot\p^\alpha\p_1{u}+\p^\alpha\p_1 f_h\cdot\p^\alpha\p_1{h})\;\mathrm{d}x\Big|\,.
\end{align*}
We divide $K_N$ into five parts:
\begin{align*}
    K_N(t)\;=\;\sum_{|\alpha|\le 1}|K_1(t)+\dots+K_5(t)|\,,
\end{align*}
where
\begin{align*}
K_1(t)\;:=&-(s+t)^{s-1}\int_{\mathbb{T}^2}\p_1\p^{\alpha}({u}\cdot\na{u})\cdot\p_1\p^{\alpha}{u}\;\mathrm{d}x\,, \notag\\
K_2(t)\;:=&-(s+t)^{s-1}\int_{\mathbb{T}^2}\p_1\p^{\alpha}({u}\cdot\na{h})\cdot\p_1\p^{\alpha}{h}\;\mathrm{d}x\,, \notag\\
K_3(t)\;:=&\;(s+t)^{s-1}\int_{\mathbb{T}^2}\p^{\alpha}(\p_1{b}\cdot\na{u})\cdot\p_1\p^{\alpha}{h}
+\p^{\alpha}(\p_1{b}\cdot\na{b})\cdot\p_1\p^{\alpha}{u}\;\mathrm{d}x\,, \notag\\
K_4(t)\;:=&\;(s+t)^{s-1}\int_{\mathbb{T}^2}\p^{\alpha}({b}\cdot\na\p_1{u})\cdot\p_1\p^{\alpha}{h}
+\p^{\alpha}({b}\cdot\na\p_1 {b})\cdot\p_1\p^{\alpha}{u}\;\mathrm{d}x\,, \notag\\
K_5(t)\;:=&\;(s+t)^{s-1}\int_{\mathbb{T}^2}\p_1\p^{\alpha}{f}_r\cdot\p_1\p^{\alpha}{h}\;\mathrm{d}x\,. \notag
\end{align*}
For $K_1$, by integration by parts and the divergence free condition for ${u}$, we write
\begin{align*}
|K_1(t)|\;\lesssim&\;(s+t)^{s-1 }\|\p_1 ({u}\cdot\na{u})(t)\|_{L^2}  \|\p_1\na {u}(t)\|_{H^{1}}
\lesssim (s+t)^{s-1 }\|\p_1\na {u}(t)\|^2_{H^{1}} \| u(t)\|_{H^3}\,.
\end{align*}
 Hence
\begin{align*}
\sup_{0\leq t\leq T} \int_0^t |K_{1}(\tau)|\;\mathrm{d}\tau\;\lesssim&\;
\max_{0\le\tau\le T}\|{u}(\tau)\|_{H^{3}}
\int_0^T (s+\tau)^{s-1}\|\p_1 \na{u}(\tau)\|^2_{H^{1}}\;\mathrm{d}\tau \\
\lesssim&\;\mathcal{Q}_{2}(T)\mathcal{E}_{3}^\frac{1}{2}(T)\,.
\end{align*}

For $K_2$, by \eqref{C2}, \eqref{C4}, the mean zero property of $u$ and integration by parts, we derive
\begin{align*}
|K_2(t)|\;=&\;\big| -(s+t)^{s-1}\int_{\mathbb{T}^2}\big(\p^{\alpha}({u}\cdot\na\p_1 {h})
+\p^{\alpha}(\p_1{u}\cdot\na{h}) \big)\cdot\p_1\p^{\alpha}{h}\;\mathrm{d}x \big| \\
\lesssim&\; (s+t)^{s-1} \big(  \|\p^\alpha (\p^{\alpha}{u}\cdot\na\p_1 {h})(t)\|_{L^2}
+\|\p_1{u}\cdot\na {h}(t)\|_{H^{2}} \big) \|\p_1{h}(t)\|_{L^2} \\
\lesssim&\; (s+t)^{s-1}  \big( \|\na {u}(t)\|_{H^1}\|\na \p_1{h}(t)\|_{H^{2}}
+\|\na\p_1{u}(t)\|_{H^{1}}\|\na{h}(t)\|_{H^{2}}\big)\|\p_1{h}(t)\|_{L^2}\,.
\end{align*}
Hence
\begin{align*}
&\sup_{0\leq t\leq T} \int_0^t |K_{2}(\tau)|\;\mathrm{d}\tau\;
\lesssim\; \max_{0\le\tau\le T}\|\na h(\tau)\|_{H^3}\\
&\qquad\qquad \cdot\int_0^T (s+\tau)^{s-1}\big(\|\na{u}(\tau)\|^2_{H^{1}}+\|\p_1 \na{u}(\tau)\|^2_{H^{1}}+\|\p_1 h(\tau)\|^2_{L^2}\big)\;\mathrm{d}\tau\\
&\lesssim\;\mathcal{E}_{4}^\frac{1}{2}(T)
\big(\mathcal{F}_{1}(T)+\mathcal{A}_{1}(T)+ \mathcal{Q}_{2}(T)\big)\,.
\end{align*}
For $K_3$, by \eqref{C1} and \eqref{C2}, integration by parts yields
\begin{align*}
|K_3(t)|\;\lesssim &\;(s+t)^{s-1} \big( \|\p_1 {b}\cdot\na{u}(t)\|_{H^{2}}\|\p_1{h}(t)\|_{L^2}
+\|\p_1{b}\cdot\na{b}(t)\|_{L^2}\|\p_1{u}(t)\|_{H^{2}} \big) \notag\\
\;\lesssim &\;(s+t)^{s-1}  \big( \|\p_1 {b}(t)\|_{H^{3}}\|\na{u}(t)\|_{H^{1}}
+\|\p_1 {b}(t)\|_{L^2}\|\na{u}(t)\|_{H^{4}}\big) \|\p_1{h}(t)\|_{L^2} \notag\\
\;&\;+(s+t)^{s-1}  \|\p_1{b}(t)\|_{L^2} \|  \na {b}(t)\|_{H^{2}} \|\p_1\nabla {u}(t)\|_{H^{1}} \\
\;\lesssim &\;(s+t)^{s-1}  \big( \|{h}(t)\|_{H^{4}}+\|{u}(t)\|_{H^{5}}+\|\psi(t)\|_{L^{2}}\big) \\
&\quad\cdot\big(\|\p_1{h}(t)\|^2_{L^2}+\|\na{u}(t)\|^2_{H^{1}}+\|\p_1\na{u}(t)\|^2_{H^{1}}\big)\,.
\end{align*}
Hence
\begin{align*}
\sup_{0\leq t\leq T} \int_0^t |K_{3}(\tau)|\;\mathrm{d}\tau
 \lesssim  \;\big(\mathcal{D}^\frac{1}{2}(T) +\mathcal{E}_{5}^\frac{1}{2}(T)  \big)
\big(\mathcal{A}_{1}(T)+ \mathcal{F}_{1}(T)+ \mathcal{Q}_{2}(T)\big)\,.
\end{align*}
For $K_4$, we recall that $h=b+({ B  '}{ B  }^{-1}\psi,0)^\top$ and note that $\|\p_1\psi\|_{H^{1}}=\|b_2\|_{H^{1}}\lesssim \|\p_1 b\|_{L^2}$, \eqref{C2} and integration by parts yield
% Deletion reason: The original mixes a participle with an imperative and uses an awkward comma before the main clause.
\begin{align*}
|K_4(t)|\;=&\;\big| (s+t)^{s-1}\int_{\mathbb{T}^2}\big(\p^{\alpha}({b}\cdot\na\p_1{u})\cdot\p_1\p^{\alpha}{b}
+\p^{\alpha}({b}\cdot\na\p_1 {b})\cdot\p_1\p^{\alpha}{u}  \\
&\quad+\p^{\alpha}({b}\cdot\na\p_1{u}_1)\p^{\alpha}( B  ' B  ^{-1}\p_1\psi)\big)\;\mathrm{d}x \big| \notag\\
\le&\;\big| (s+t)^{s-1}
\int_{\mathbb{T}^2}\big(\p^\alpha{b}\cdot\na\p_1{u}\cdot\p_1\p^{\alpha}{b}
+(\p^\alpha{b}\otimes \p_1{b}): \nabla\p_1\p^{\alpha}{u}\big) \;\mathrm{d}x \big| \\
&\;+(s+t)^{s-1}\| {b}\cdot\na \p_1{u}_1(t)\|_{H^{1}} \|\p_1 \psi(t)\|_{H^{1}}
 \notag\\
\;\lesssim &\; (s+t)^{s-1} \big(\| \na^{\leq 1}b\cdot \nabla \p_1 u(t)\|_{H^1} \|\p_1 b(t)\|_{L^2}
+ \| \na^{\leq 1}b(t)\|_{H^2}\| \p_1 b(t)\|_{L^2} \| \na \p_1 u(t)\|_{H^1} \big) \\
&\; +(s+t)^{s-1} \|b(t)\|_{H^{2}} \|\na \p_1{u}(t)\|_{H^{1}} \|\p_1 b(t)\|_{L^2}\\
\;\lesssim &\;(s+t)^{s-1}  \big( \|{h}(t)\|_{H^{3}}+\|{u}(t)\|_{H^{5}}+\|\psi(t)\|_{L^{2}}\big)
\cdot\big(\|\p_1{h}(t)\|^2_{L^2}+\|\p_1\na{u}(t)\|^2_{H^{1}}\big)\,.
\end{align*}
Hence
\begin{align*}
\big| \int_0^t |K_{4}(\tau)| \;\mathrm{d}\tau\;
\lesssim\;\big(\mathcal{E}_{5}^\frac{1}{2}(T)+\mathcal{D}^\frac{1}{2}(T)\big)
\big(\mathcal{A}_{1}(T)+ \mathcal{Q}_{2}(T)\big)\,.
\end{align*}
For $K_5$, \eqref{C2} yields
\begin{align*}
|K_{5}(t)| \lesssim &\; (s+t)^{s-1}\|\p_1 {f}_r(t)\|_{H^{2}} \|\p_1 h_1(t)\|_{L^2}\\
\lesssim &\; (s+t)^{s-1}\big(\| \p_1{u}_2\psi(t)\|_{H^{2}}+\|u_2 \p_1\psi(t)\|_{H^{2}}\big)\cdot
\|\p_1 h_1(t)\|_{L^2}\\
\lesssim &\; (s+t)^{s-1} \| \p_1 \nabla u (t) \|_{H^{1}}
\big( \|\psi(t)\|_{L^2}+\|h(t)\|_{H^2}\big) \|\p_1 h(t)\|_{L^2} \,.
\end{align*}
Hence
\begin{align*}
\sup_{0\leq t\leq T} \int_0^t |K_{5}(\tau)|\;\mathrm{d}\tau\;
\lesssim\;\big(\mathcal{E}_{2}^\frac{1}{2}(T)+\mathcal{D}^\frac{1}{2}(T)\big)
\big(\mathcal{A}_{1}(T)+ \mathcal{Q}_{2}(T)\big)\,.
\end{align*}
Consequently,
\begin{align*}
\sup_{0\leq t\leq T} \int_0^t K_N(\tau)\;\mathrm{d}\tau\;
\lesssim\;\big(\mathcal{E}_{5}^\frac{1}{2}(T)+\mathcal{D}^\frac{1}{2}(T)\big)
\big(\mathcal{A}_{1}(T)+ \mathcal{F}_{1}(T)+\mathcal{Q}_{2}(T)\big)\,.
\end{align*}

Next, we estimate $\sup_{0\leq t\leq T} \int_0^t M_N(\tau)\;\mathrm{d}\tau $. Recalling that
\begin{align*}
M_N(t)\;=&\;\sum_{|\alpha|\le s-1}\Big|(s+t)\int_{\mathbb{T}^2}(\p^\alpha\p_1 f_u\cdot\p^\alpha\p_1{u}+\p^\alpha\p_1 f_h\cdot\p^\alpha\p_1{h})\;\mathrm{d}x\Big|\,.
\end{align*}
Similarly to $K_N$, we divide $M_N$ into four parts:
\begin{align*}
    M_N(t)\;=\;\sum_{|\alpha|\le s-1}|M_1(t)+\dots+M_4(t)|\,,
\end{align*}
where
\begin{align*}
M_1(t)\;:=&-(s+t)\int_{\mathbb{T}^2}\p_1\p^{\alpha}({u}\cdot\na{u})\cdot\p_1\p^{\alpha}{u}\;\mathrm{d}x\,, \notag\\
M_2(t)\;:=&(s+t)\int_{\mathbb{T}^2}\big(-\p^{\alpha}({u}\cdot\na\p_1{h})+\p^{\alpha}(\p_1{b}\cdot\na{u})\big)\cdot\p_1\p^{\alpha}{h}\;\mathrm{d}x\,, \notag\\
M_3(t)\;:=&\;(s+t)\int_{\mathbb{T}^2}\big(-\p^{\alpha}(\p_1{u}\cdot\na{h})\cdot\p_1\p^{\alpha}{h}
+\p^{\alpha}(\p_1{b}\cdot\na{b})\cdot\p_1\p^{\alpha}{u} \\
&\qquad+\p^{\alpha}({b}\cdot\na\p_1{u})\cdot\p_1\p^{\alpha}{b}\big)\;\mathrm{d}x\,, \notag\\
M_4(t)\;:=&\;(s+t)\int_{\mathbb{T}^2}\big(\p^{\alpha}({b}\cdot\na\p_1 {b})\cdot\p_1\p^{\alpha}{u}+\p^{\alpha}({b}\cdot\na\p_1{u_1})\p^{\alpha}({ B  ' B  ^{-1}\p_1\psi}) \\
&\qquad+\p_1\p^{\alpha}{f}_r\cdot\p_1\p^{\alpha}{h}\big)\;\mathrm{d}x\,. \notag
\end{align*}
Using \eqref{bh}, \eqref{bh1}, \eqref{C2}, \eqref{C4}, the symmetry property, and integration by parts, we obtain \
\begin{align*}
|M_1(t)|\; &\lesssim\;\|\na u(t)\|_{H^{s-1}}(s+t)\|\p_1\na u(t)\|^2_{H^{s-2}}\,,\\
%&M_2(t)\;\lesssim\;(s+t)\|\na u(t)\|_{H^{s-2}}\|\p_1 h(t)\|^2_{H^{s-1}}\,,\\
|M_2(t)|\;&\lesssim\;(s+t)^\frac{1}{2}\|\p_1 h(t)\|_{H^{s-1}}(s+t)^\frac{1}{2}\|\na u(t)\|_{H^{s-1}}\|\p_1 h(t)\|_{H^{s-1}}\,,\\
|M_3(t)+M_4(t)|\;&\lesssim\;\big(\|h(t)\|_{H^{s}}+\|\psi(t)\|_{L^{2}}\big)(s+t)\|\p_1\na u(t)\|_{H^{s-2}}\|\p_1 h(t)\|_{H^{s-1}}\,,\\
%M_4(t)
&\quad+\;\big(\|h(t)\|_{H^{s}}+\|\psi(t)\|_{L^{2}}\big)(s+t)^\frac{1}{2}\|\p_1 h(t)\|_{H^{s-2}}(s+t)^\frac{1}{2}\|\na\p_1 u(t)\|_{H^{s-1}}\,.
\end{align*}
By the interpolation inequality,
we obtain
\begin{align*}
(s+t)\|\p_1 h(t)\|_{H^{s-2}}^2\;\le&\;\big((s+t)^{s-1}\|\p_1 h(t)\|_{L^{2}}^2\big)^\frac{1}{s-1}\big(\|\p_1 h(t)\|_{H^{s-1}}^2\big)^\frac{s-2}{s-1}\,,\\
(s+t)\|\na u(t)\|_{H^{s-1}}^2\;\le&\;\big((s+t)^{s-1}\|\na u(t)\|_{H^{1}}^2\big)^\frac{1}{s-1}\big(\|\na u(t)\|_{H^{s}}^2\big)^\frac{s-2}{s-1}\,, \\
(s+t)^2\|\na\p_1 u(t)\|_{H^{s-2}}^2\;\le&\;\big((s+t)^{s-1}\|\na\p_1 u(t)\|_{H^{1}}^2\big)^\frac{1}{s-2}\big((s+t)\|\na\p_1 u(t)\|_{H^{s-1}}^2\big)^\frac{s-3}{s-2}\,.
\end{align*}
Hence
\begin{align*}
&\sup_{0\leq t\leq T} \int_0^t |M_1(\tau)|\;\mathrm{d}\tau \;
\lesssim\;\mathcal{E}^{\frac12}_{s}(T)\mathcal{Q}_{s-1}(T)\,,\\
&\sup_{0\leq t\leq T}\int_0^t  |M_2(\tau)|\;\mathrm{d}\tau \;
\lesssim\;\mathcal{Q}^\frac{1}{2}_{s}(T)\mathcal{F}^\frac{1}{2}_{s-1}(T)\mathcal{B}^\frac{1}{2}_{s}(T)
\lesssim
\mathcal{Q}^\frac{1}{2}_{s}(T)
%\mathcal{F}^\frac{1}{2}_{s-1}(t)
\mathcal{F}_{1}^\frac{1}{2(s-1)}(T)\mathcal{E}_{s}^\frac{s-2}{2(s-1)}(T)
\mathcal{B}^\frac{1}{2}_{s}(T) \,,\\
&\sup_{0\leq t\leq T} \int_0^t | M_3(\tau)+M_4(\tau) |\;\mathrm{d}\tau \;
\lesssim\;\big(\mathcal{E}_{s}^\frac{1}{2}(T)+\mathcal{D}^\frac{1}{2}(T)\big)
\big(\mathcal{Q}_{s-1}^\frac{1}{2}(T)\mathcal{B}_{s}^\frac{1}{2}(T)
+\mathcal{A}^\frac{1}{2}_{s-1}(T)\mathcal{Q}^\frac{1}{2}_{s}(T) \big) \\
&\qquad \lesssim\;\big(\mathcal{E}_{s}^\frac{1}{2}(T)+\mathcal{D}^\frac{1}{2}(T)\big)
\big( \mathcal{Q}_{2}^\frac{1}{2(s-2)}(T)\mathcal{Q}_{s}^\frac{s-3}{2(s-2)}(T)
\mathcal{B}_{s}^\frac{1}{2}(T)
+\mathcal{A}_{1}^\frac{1}{2(s-1)}(T)\mathcal{B}_{s}^\frac{s-2}{2(s-1)}(T)
\mathcal{Q}^\frac{1}{2}_{s}(T)\big)\,.
\end{align*}
Consequently, by Young's inequality, we conclude
\begin{align*}
\sup_{0\leq t\leq T} \int_0^t M_N(\tau)\;\mathrm{d}\tau\notag
\lesssim&\big(\mathcal{Q}_{s}^\frac{1}{2}(T)+\mathcal{E}_{s}^\frac{1}{2}(T)+\mathcal{D}^\frac{1}{2}(T)\big)\notag\\
&\,\,\cdot\Big(\mathcal{E}_{s}(T)+\mathcal{B}_{s}(T)
+\mathcal{A}_{1}(T)+\mathcal{F}_{1}(T)+\mathcal{Q}_{2}(T)+\mathcal{Q}_{s}(T)\Big)\,.
\end{align*}

\subsection{Estimate for $\sup_{0\leq t\leq T} \int_0^t (V_N+J_N)(\tau)\;\mathrm{d}\tau $}
Recalling that
 \begin{align*}
 V_N(t)\;=&\;\Big|(s+t)^{s-1}\int_{\mathbb{T}^2}f_u\cdot{ B  ^{-1}}\p_1{h}\;\mathrm{d}x\Big|
 +\Big|(s+t)^{s-1}\int_{\mathbb{T}^2}{u}\cdot{ B  ^{-1}}\p_1 f_h\;\mathrm{d}x\Big|\,, \\
J_N(t)\;=&\;\sum_{|\alpha|\le 1}\Big|(s+t)^{s-1}\int_{\mathbb{T}^2}(\p^\alpha f_u\cdot\p^\alpha{u})\;\mathrm{d}x\Big|\,.
\end{align*}
By using integration by part, we estimate
\begin{align*}
V_N(t)+J_N(t) \;\lesssim &\; (s+t)^{s-1}
\big( \|u(t)\|_{H^2}+\|\p_1 h(t)\|_{L^2}\big) \big( \|f_u(t)\|_{L^2}+\|f_h(t)\|_{L^2}\big).
\end{align*}
Note from \eqref{C2} that
\begin{align*}
\| {b}\cdot\na{b}(t)\|_{L^2}
\;\le \;\| b_1\p_1 b(t)\|_{L^2}+\|b_2\p_2 b(t)\|_{L^2}
\;\lesssim \;\| b(t)\|_{H^{2}}\|\p_1 b(t)\|_{L^2}\,.
\end{align*}
Hence
\begin{align*}
\| f_u(t)\|_{L^2}
&\;\lesssim \;  \| u(t)\|_{H^1}\|\na u(t)\|_{H^1}+
\big( \| h(t)\|_{H^{2}}+\| \psi(t)\|_{L^2}\big)\|\p_1 h(t)\|_{L^2} \, , \\
\| f_h(t)\|_{L^2}
&\;\lesssim \;  \| \na u(t)\|_{H^1}
\big( \| h(t)\|_{H^{2}}+\| \psi(t)\|_{L^2}\big) \, .
\end{align*}
Thus
\begin{align*}
& (V_N+J_N)(t) \\
&\;\lesssim \; (s+t)^{s-1} \big( \| \na{u}(t)\|_{H^{1}}^2+\|\p_1 h(t)\|^2_{L^2}\big)
\big(\| u (t)\|_{H^{1}}+\| h(t)\|_{H^{2}} +\|\psi(t) \|_{L^2}\big)\,.
\end{align*}
Consequently,
\begin{align*}
\sup_{0\leq t\leq T} \int_0^t (V_N+J_N)(\tau)\;\mathrm{d}\tau \;
\lesssim&\; \big( \mathcal{E}^{\frac12}_{2}(T)+\mathcal{D}^{\frac12}(T) \big)\big( \mathcal{F}_{1}(T)+\mathcal{A}_{1}(T) \big)\,.
\end{align*}

\section{Acknowledgments}
The authors were supported by NSFC grant no. 12571247.


\begin{thebibliography}{999}
%\bibitem{AP} H. Abidi and M. Paicu,  Global existence for the magnetohydrodynamic system in critical spaces, {\it Proc. Roy. Soc. Edinburgh Sect. A, \bf 138} (2008), no. 3, 447--476.	

\bibitem{AZ} H. Abidi and P. Zhang,
On the global solution of 3D MHD system with initial data near
equilibrium, {\it Comm. Pure Appl. Math. \bf 70} (2017), no. 8,  1509--1561.	

\bibitem{Al} H. Alfv\'en, Existence of electromagnetic-hydrodynamic waves,\textit { Nature, {\bf 150}} (1942), 405--406.

\bibitem{Al2}  H. Alfv\'en, \textit {Cosmical Electrodynamics, the international series of monographs on physics}, Oxford: Clarendon Press, 1953.

%	\bibitem{BCD} H. Bahouri, J. Y.  Chemin and R. Danchin,
%	\textit{Fourier analysis and nonlinear partial differential equations},
%	Grundlehren der mathematischen Wissenschaften, 2011, 343.

%\bibitem{BSS} C. Bardos, C. Sulem and P. L. Sulem, Longtime dynamics of a conductive fluid in the presence of a strong magnetic field, {\it Trans. Amer. Math. Soc. \bf 305} (1988), no. 1, 175--191.

\bibitem{Bis} D. Biskamp, {\it Nonlinear Magnetohydrodynamics}, Cambridge University Press, Cambridge, 1993.

\bibitem{Caba} H. Cabannes, {\it Theoretical Magneto-FluidDynamics}, Academic Press, New York, London, 1970.

\bibitem{CHZ} Y. Cai, B. Han and N. Zhao, On the energy method for the global solutions to the three dimensional incompressible non-resistive MHD near equilibrium,  {\it J. Math. Phys. \bf{66}} (2025), no. 7, Paper No. 071501, 20 pp.

\bibitem{CHZ26} Y. Cai, B. Han and N. Zhao, Global solutions of the 2D incompressible non-resistive MHD under sheared magnetic field.
ArXiv:2606.29160, 2026.

%\bibitem{CaiLei} Y. Cai and Z. Lei, Global well-posedness of the incompressible magnetohydrodynamics, {\it Arch. Ration. Mech. Anal. \bf 228}  (2018), no. 3, 969--993.

%\bibitem{CRW} C. Cao, D. Regmi and J. Wu,  The 2D MHD equations with horizontal dissipation and horizontal magnetic diffusion, {\it J. Differential Equations, \bf 254} (2013), no. 7, 2661--2681.

%\bibitem{CW} C. Cao and J. Wu,  Global regularity for the 2D MHD equations with mixed partial dissipation and magnetic diffusion, {\it Adv. Math. \bf 226} (2011), no. 2, 1803--1822.	

%\bibitem{CWY} C. Cao, J. Wu and B. Yuan, The 2D incompressible magnetohydrodynamics equations with only magnetic diffusion, {\it SIAM J. Math. Anal.} {\bf 46} (2014), no. 1,  588--602.

%\bibitem{CMRR} J. Y. Chemin, D. S. McCormick, J. C. Robinson and J. L. Rodrigo, Local existence for the non-resistive MHD equations in Besov spaces, {\it Adv. Math. \bf 286} (2016), 1--31.

%\bibitem{CZZ} W. Chen, Z. Zhang, J. Zhou, Global well-posedness for the 3-D MHD equations with partial diffusion in the periodic domain, {\it Sci. China Math. \bf 65} (2022), no. 2, 309--318.

\bibitem{Davi} P. A. Davidson, {\it An Introduction to Magnetohydrodynamics},  Cambridge University Press, Cambridge, 2001.

\bibitem{DZ} W. Deng and P. Zhang, Large Time Behavior of Solutions to 3-D MHD System with Initial Data Near Equilibrium, {\it Arch. Ration. Mech. Anal. \bf 230} (2018), no. 3, 1017--1102.

\bibitem{DPZ}
S. Ding, R. Pan and Y. Zhu, Global well-posedness of 2D incompressible MHD equations
without magnetic diffusion, arXiv:2505.15532, 2025.
%\bibitem{DLW} B. Dong, Y. Jia, J. Li and J. Wu, Global regularity and time decay for the 2D magnetohydrodynamic equations with fractional dissipation and partial magnetic diffusion, {\it J. Math. Fluid Mech. \bf 20} (2018), no. 4, 1541--1565.

%\bibitem{DLW18} B. Dong, J. Li and J. Wu, Global regularity for the 2D MHD equations with partial hyper-resistivity, {\it Int. Math. Res. Not.} (2019), no. 14, 4261--4280.

%\bibitem{DL} G. Duvaut and J. L. Lions, In\'equations en thermo\'elasticit\'e et magn\'etohydro-dynamique, {\it Arch. Ration. Mech. Anal. \bf 46} (1972), 241--279.
%
%\bibitem{Fe1} C. L. Fefferman, D. S. McCormick, J. C. Robinson and J. L. Rodrigo, Higher order commutator estimates and local existence for the non-resistive MHD equations and related models, {\it J. Funct. Anal. \bf 267} (2014), no. 4, 1035--1056.
%
%\bibitem{Fe2} C. L. Fefferman, D. S. McCormick, J. C. Robinson and J. L. Rodrigo, Local existence for the non-resistive MHD equations in nearly optimal Sobolev spaces, {\it Arch. Ration. Mech. Anal. \bf 223} (2017), no. 2, 677--691.

\bibitem{FPSM} U. Frisch, A. Pouquet, P. L. Sulem and M. Meneguzzi,  Special issue
on two dimensional turbulence, \emph{J. Mec. Theor. Appl.} 1983, 191-216.

%\bibitem{HXY} L. He, L. Xu and P. Yu, On global dynamics of three dimensional magnetohydrodynamics: nonlinear stability of Alfv\'{e}n waves, {\it Ann. PDE \bf 4} (2018), no. 1, Paper No. 5, 105 pp.
%https://doi.org/10.1007/s40818-017-0041-9.

%\bibitem{Hu} X. Hu, Global existence for two dimensional compressible magnetohydrodynamic flows with zero magnetic diffusivity, arXiv: 1405.0274v1, 2014.

%\bibitem{HL} X. Hu and F. Lin, Global Existence for Two Dimensional Incompressible Magnetohydrodynamic Flows with Zero Magnetic Diffusivity, arXiv: 1405.0082v1, 2014.

%\bibitem{HW} X. Hu and D. Wang, Global existence and large-time behavior of solutions to the three-dimensional equations of compressible magnetohydrodynamic flows, {\it Arch. Ration. Mech. Anal. \bf 197} (2010), no.1, 203--238.

%\bibitem{HLi} X. Huang and J. Li, Serrin-type blowup criterion for viscous, compressible, and heat conducting Navier-Stokes and magnetohydrodynamic flows, {\it Comm. Math. Phys. \bf 324} (2013), no. 1, 147--171.

%\bibitem{JiangJ} F. Jiang and S. Jiang, Asymptotic behaviors of global solutions to the two-dimensional non-resistive MHD equations with large initial perturbations, {\it Adv. Math. \bf 393} (2021), Paper No. 108084, 79 pp.

%\bibitem{JNW} Q. Jiu, D. Niu, J. Wu, X. Xu and H. Yu, The 2D magnetohydrodynamic equations with magnetic diffusion, {\it Nonlinearity \bf 28} (2015), no. 11,  3935--3955.

%\bibitem{JZ} Q. Jiu and J. Zhao, Global regularity of 2D generalized MHD equations with magnetic diffusion, {\it Z. Angew. Math. Phys. \bf 66} (2015), no.3, 677--687.

%\bibitem{KP}T. Kato, G. Ponce, Commutator estimates and the Euler and Navier- Stokes equations, {\it Comm. Pure Appl. Math. \bf 41} (1988), no. 7, 891--907.

\bibitem{Kr} Kraichnan, RH, Inertial-range spectrum of hydromagnetic turbulence,
\emph{Phys. Fluids} 8 (1965), 1385--1387.

%\bibitem{Lei} Z. Lei, On axially symmetric incompressible magnetohydrodynamics in three dimensions, {\it J. Differential Equations, \bf 259} (2015), no. 7, 3202--3215.

%\bibitem{LeiZ} Z. Lei and Y.  Zhou, BKM's criterion and global weak solutions for magnetohydrodynamics with zero viscosity, {\it Discrete Contin. Dyn. Syst., \bf 25} (2009), no. 2, 575--583.

%	\bibitem{Lin} F. H. Lin, Some analytical issues for elastic complex fluids, \textit{Comm. Pure Appl. Math.,\bf 65} (2012), no. LXV, 893--919.

%	\bibitem{LLZ} F. H. Lin, C. Liu, and P. Zhang, On hydrodynamics of viscoelastic fluids, \textit{Comm. Pure Appl. Math., \bf 58 } (2005), no. 11, 1437--1471.	

\bibitem{LXZ1} F. H. Lin, L. Xu, and  P. Zhang, Global small solutions to 2-D incompressible MHD system, { \it J. Differential Equations \bf 259} (2015), no. 10, 5440--5485.

\bibitem{LZ14} F. H. Lin and P. Zhang, Global small solutions to an MHD-type system: the three-dimensional case. \textit{Comm. Pure Appl. Math.} 67 (2014), no. 4, 531--580.	

\bibitem{LZ} F. H. Lin and T. Zhang, Global small solutions to a complex fluid model in three dimensional, {\it  Arch. Ration. Mech. Anal., \bf 216} (2015), no. 3, 905--920.

\bibitem{PZZ} R. Pan, Y. Zhou and Y. Zhu,  Global classical solutions of three dimensional viscous MHD system without magnetic diffusion on periodic boxes, {\it Arch. Ration. Mech. Anal.  \bf  227} (2018), no. 2, 637--662.

\bibitem{PF} E. Priest and T. Forbes, {\it Magnetic Reconnection, MHD Theory and Applications}, Cambridge University Press, Cambridge, 2000.

\bibitem{RWXZ} X. Ren, J. Wu, Z. Xiang and Z. Zhang, Global existence and decay of smooth solution for the 2-D MHD equations without magnetic diffusion, {\it J. Funct. Anal. \bf 267} (2014), no. 2, 503--541.

%\bibitem{RWXZ2} X. Ren, Z. Xiang and Z. Zhang, Global well-posedness for the 2D MHD equations without magnetic diffusion in a strip domain, {\it Nonlinearity \bf 29} (2016), no. 4, 1257--1291.

%\bibitem{ST} M. Sermange and R. Temam, Some mathematical questions related to the MHD equations,
%{\it Comm. Pure Appl. Math. \bf 36} (1983), no. 5, 635--664.

\bibitem{TW} Z. Tan and Y. Wang, Global well-posedness of an initial-boundary value problem for viscous non-resistive MHD systems,  {\it SIAM J. Math. Anal. \bf 50} (2018), no. 1, 1432--1470.

%\bibitem{WeiZ} D. Wei and Z. Zhang, Global well-posedness of the MHD equations in a homogeneous magnetic field, {\it Anal. PDE \bf 10} (2017), no. 6,  1361--1406.

%\bibitem{WeiZ1} D. Wei and Z. Zhang, Global well-posedness of the MHD equations via the comparison principle. {\it Sci. China Math. \bf 61} (2018), no. 11, 2111--2120.

%\bibitem{WeiZ2} D. Wei and Z. Zhang, Global well-posedness for the 2-D MHD equations with magnetic diffusion, {\it Commun. Math. Res. \bf 36} (2020), no. 4, 377--389.

%\bibitem{Wu18}J. Wu, The 2D magnetohydrodynamic equations with partial or fractional dissipation,  {\it Lectures on the analysis of nonlinear partial differential equations}, Part 5, 283--332, Morningside Lect. Math., 5, Int. Press, Somerville, MA, 2018.

%\bibitem{WW} J. Wu and Y. Wu, Global small solutions to the compressible 2D magnetohydrodynamic system without magnetic diffusion, {\it Adv. Math. \bf 310} (2017), 759--888.

%\bibitem{WWX} J. Wu, Y. Wu and X. Xu, Global small solution to the 2D MHD system with a velocity damping term, {\it SIAM J. Math. Anal. \bf 47} (2015), no. 4, 2630--2656.

%\bibitem{WZ} J. Wu and Y. Zhu, Global solutions of 3D incompressible MHD system with mixed partial dissipation and magnetic diffusion near an equilibrium, \textit{ Adv. Math., {\bf 377}}  (2021), Paper No. 107466, 26 pp.

%\bibitem{WZ-2} J. Wu and Y. Zhu, Global well-posedness for 2D non-resistive compressible MHD system in periodic domain. {\it J. Funct. Anal.} {\bf 283} (2022), no. 7, Paper No. 109602, 49 pp.

\bibitem{XZ} L. Xu and P. Zhang, Global small solutions to three-dimensional incompressible magnetohydrodynamical system, \textit{ SIAM J. Math. Anal., \bf 47} (2015),  no. 1, 26--65.

%\bibitem{Ye} Z. Ye, Remark on the global regularity of 2D MHD equations with almost Laplacian magnetic diffusion, {\it J. Evol. Equ. \bf 18} (2018), no. 2,  821--844.

%\bibitem{YZ} B. Yuan and J. Zhao, Global regularity of 2D almost resistive MHD equations, {\it Nonlinear Anal. Real World Appl. \bf 41} (2018), 53--65.

%\bibitem{CuiZ} C. Zhai and T. Zhang, Global existence and uniqueness theorem to 2-D incompressible non-resistive MHD system with non-equilibrium background magnetic field, \textit{J. Differential Equations  \bf 261 }(2016), no. 6, 3519--3550.	

\bibitem{ZhangT} T. Zhang, An elementary proof of the global existence and uniqueness theorem to 2-D incompressible non-resistive MHD system, arXiv: 1404.5681v1, 2014.

%\bibitem{ZhangT2}T. Zhang,  Global solutions to the 2D viscous, non-resistive MHD system with large background magnetic field. {\it J. Differential Equations \bf 260} (2016), no. 6, 5450--5480.

%\bibitem{ZZ} Y. Zhou and Y. Zhu,  Global classical solutions of 2D MHD system with only magnetic diffusion on periodic domain, {\it J. Math. Phys. \bf 59} (2018), no. 8, 081505, 12 pp.

\bibitem{C} T. Kato and G. Ponce, Commutator estimates and the euler and navier--stokes equations, \textit{ Comm. Pure Appl. Math., \bf 41} (1988),  no. 7, 891--907.



\end{thebibliography}
\end{document}